\documentclass[preprint,11pt,number,nopreprintline]{elsarticle}
\usepackage[T1]{fontenc}
\usepackage{lmodern,mathtools,amssymb,amsthm,booktabs,microtype,enumitem}
\usepackage[a4paper,margin=26mm,top=25mm,bottom=25mm,headheight=15pt]{geometry}
\usepackage{tikz,pgfplots}
\pgfplotsset{compat=1.18}
\usetikzlibrary{arrows.meta,positioning,shapes.geometric,calc}
\usepackage[font=small,labelfont=bf]{caption}
\usepackage[hidelinks]{hyperref}
\hypersetup{pdftitle={Rational descent and prime spectra for hollow configurations},pdfauthor={Alban Kryeziu}}
\newtheorem{thm}{Theorem}[section]
\newtheorem{prop}[thm]{Proposition}
\newtheorem{lem}[thm]{Lemma}
\newtheorem{cor}[thm]{Corollary}
\theoremstyle{remark}
\newtheorem*{rem}{Remark}
\newcommand{\Z}{\mathbb Z}
\newcommand{\R}{\mathbb R}
\newcommand{\T}{\mathbb T}
\newcommand{\Q}{\mathbb Q}
\newcommand{\K}{{\overline{\Q}}}
\newcommand{\Fp}{\mathbb F_p}
\newcommand{\one}{\mathbf 1}
\newcommand{\ce}{\operatorname{cr}_{e}}
\newcommand{\cp}{\operatorname{cr}_{p}}
\newcommand{\Sp}{\mathcal S}

\DeclareMathOperator{\conv}{conv}
\DeclareMathOperator{\aff}{aff}

\DeclareMathOperator{\Gal}{Gal}
\DeclareMathOperator{\relint}{relint}

\setlist{itemsep=2pt,topsep=4pt,leftmargin=2em}
\allowdisplaybreaks[2]
\begin{document}
\begin{frontmatter}
\title{Rational descent and prime spectra for hollow configurations}
\author[tuc,rug]{Alban Kryeziu\corref{cor}}
\cortext[cor]{Corresponding author. ORCID \href{https://orcid.org/0009-0009-5913-2415}{0009-0009-5913-2415}.}
\ead{alban.kryeziu@tu-clausthal.de}
\affiliation[tuc]{organization={Institute of Mathematics, Clausthal University of Technology},
addressline={Erzstra\ss e 1}, postcode={38678}, city={Clausthal-Zellerfeld}, country={Germany}}
\affiliation[rug]{organization={Department of Operations, Faculty of Economics and Business, University of Groningen},
addressline={Nettelbosje 2}, postcode={9747 AE}, city={Groningen}, country={The Netherlands}}
\begin{abstract}
Let $M_p(t)$ be the largest size of a subset of $\mathbb F_p^t$ in which
every zero sum of length $p$ is constant, with repetitions allowed.
We prove the dimension-five case of Zakharov's stabilization conjecture
and give an independent proof in dimension four, previously settled by
Peng and Wu.
For fixed $t\le5$ and all sufficiently large primes $p$, $M_p(t)$
equals $L(t)$, the maximum number of vertices of a rational
polytope of dimension at most $t$ whose positive-dimensional faces
have no relative interior point in the affine lattice generated by
their own vertices. In particular, the Erd\H{o}s--Ginzburg--Ziv constant of
$\mathbb F_p^5$ is $L(5)p+o(p)$. The proof in dimension five is computer-assisted.
We represent the zero-sum condition by a finite family of quadratic
systems independent of the prime. Over the algebraic numbers these
systems lead to a rational descent problem. A second projection of
facets with nineteen or twenty labels allows us to solve the remaining
compatibility problem in dimension five. For any $t$ and $N$, we give an algorithm
for finding a univariate polynomial whose solvability modulo $p$
characterizes $M_p(t)\ge N$. The set of such primes has computable
rational density.
An exact correspondence with empty lattice simplices gives a logarithmic
asymptotic for the deficit of their maximal cyclicity rank.
\end{abstract}
\end{frontmatter}
\thispagestyle{empty}

\section{Introduction}\label{intro}

For a prime $p$, how large can a set $S\subseteq\Fp^t$ be if
\[
  x_1,\ldots,x_p\in S,\quad x_1+\cdots+x_p=0
           \quad\Longrightarrow\quad x_1=\cdots=x_p?
\]
Call such a set \emph{$p$-hollow} and denote the largest size by
$M_p(t)$. Repetitions are allowed. The binary cube $\{0,1\}^t$ is $p$-hollow
for every $p$, by considering one coordinate at a time.
The problem controls the leading term of the Erd\H{o}s--Ginzburg--Ziv
constant. If $s(G)$ denotes the least length forcing a zero-sum
subsequence of length $\exp(G)$ in every sequence over a finite
abelian group $G$, Zakharov \cite[Theorem~1.2]{Z} proved that for fixed $t\ge1$,
\begin{equation}\label{zakasym}
             s(\Fp^t)=p M_p(t)+o(p)
                 \qquad(p\to\infty).
\end{equation}
The unresolved issue in this formula is the
dependence of the integer $M_p(t)$ on the prime.

For a finite set $X$ of rational points write $\aff_{\Z}X$ for the
set of its integer affine combinations. Following Zakharov
\cite[Definition~1.4]{Z}, call a rational polytope $P$ \emph{hollow} if
\[
 \relint F\ \cap\ \aff_{\Z}(\operatorname{vert}F)=\varnothing
       \qquad\text{for every positive-dimensional face }F\text{ of }P,
\]
including $P$ itself if $\dim P>0$. The vertices of each face generate its lattice.
Let $L(t)$ be the largest vertex count of a hollow polytope of dimension
at most~$t$. Zakharov showed that $M_p(t)\ge L(t)$
for all sufficiently large primes and conjectured eventual equality
\cite[Proposition~1.5 and Conjecture~1.6]{Z}.

\begin{thm}[Stabilization]\label{stabilize}
For $1\le t\le5$ one has
\[
                 M_p(t)=L(t)
       \quad\text{for all sufficiently large primes }p.
\]
There is an algorithm which computes $L(t)$ and the complete finite
set of exceptional primes for each of these $t$. In particular,
$s(\Fp^5)=L(5)p+o(p)$.
\end{thm}

The new case $t=5$ uses finite enumerations in dimensions two and three.
We do not run the general algorithm for $L(t)$ and the exceptional
primes. The values of $L(4)$ and $L(5)$ remain undetermined here.

\subsection{The geometric problem}

Set $W(t)=\limsup_{p\to\infty}M_p(t)$ and $M(t)=\sup_p M_p(t)$,
where $M_p(0)=1$. We will express $W(t)$ and $L(t)$ as maxima of the
same problem over $\K$ and over $\Q$, respectively. The point of this
reformulation is that a zero sum whose length varies with $p$ can be
tested by a fixed finite collection of interpolation requirements.
An admissible tuple has a space of affine evaluations $V$. When all
but one of its basis rows can be chosen rational, one solves a finite
collection of rational linear systems subject to nonvanishing conditions.
Otherwise the rational rows give a projection onto a lattice polytope
with no interior lattice point. Flat incidences in that projection
suffice in dimension four.

The cases through dimension three are discussed in \cite{Z}.
Han and Zhang \cite{HZ} and Peng and Wu \cite{PW3} obtain stronger
results on zero-sum sequences in rank three. In recent preprints,
Peng and Wu \cite{PW4} prove stabilization in dimension four and
$20\le L(4)\le32$, and Wu and Peng \cite{WP} prove
\[
              W(5)\le\max\{L(5),46\}.
\]
Edel's lower bound $L(5)\ge42$ \cite{Edel,Z} leaves precisely the
sizes $43,44,45,46$ to consider under their estimate.
We give a proof starting from the rational projection, without using
the numerical upper bounds of \cite{PW4,WP}.

Proposition~\ref{main4} gives an independent proof of the case $t=4$
of Theorem~\ref{stabilize} by rational projection. It does not recover
the bound $L(4)\le32$ of Peng and Wu \cite{PW4}. We use their
congruence on planes of mass nine in \eqref{congruence}. From Wu and
Peng we use the second contraction \cite[Section~2]{WP} in
Section~\ref{mom} and a characteristic-zero form of their gluing
argument \cite[Section~6]{WP} in Lemma~\ref{glue}. The new steps are
the uniform interpolation systems of Section~\ref{prime}, rational
descent in Section~\ref{de}, and the second projection of large facets
in Section~\ref{dimfive}. The resulting facet test excludes the four
remaining sizes in the tetrahedral case.

The central obstacle in dimension five occurs for a projection into
$3\Delta_3$, where $\Delta_j=\conv(0,e_1,\ldots,e_j)$ is the standard
$j$-simplex. The four facets can impose four lines in the same
two-dimensional coefficient space. Three lines admit simultaneous
rational coordinates, while four have a cross-ratio obstruction.
To apply Lemma~\ref{glue}, we examine the rational projection
of each large facet in turn.
For a facet with nineteen or twenty labels, a second projection
restricts the \emph{ordered} multiplicities on its ten sites.
These restrictions force at least one of the four facets to have
a rational evaluation space. On smaller facets the location of an
integer mean permits a further restriction of the relevant supports.
Section~\ref{dimfive} gives the argument, including a worked example
at the upper endpoint of the range in \cite{WP}.

\subsection{Prime spectra}

For $N\ge1$ and $t\ge0$ put $\Sp_{N,t}=\{p\text{ prime}:M_p(t)\ge N\}$.
The interpolation systems give an arithmetic statement in every dimension.

\begin{thm}[Computable prime spectra]\label{mainalg}
Given $N,t$, one can compute a polynomial $D_{N,t}\in\Z[X]$ such that
for every prime $p$,
\[
   p\in\Sp_{N,t}\quad\Longleftrightarrow\quad
                    D_{N,t}\text{ has a root modulo }p .
\]
The natural density of this set among primes is rational and
computable. Emptiness, finiteness and cofiniteness are decidable.
In the finite or cofinite case one can list the set or its complement,
respectively. These are computability assertions. We give no quantitative
bounds on the degree or coefficient height of $D_{N,t}$ or on the running time.
\end{thm}

The arithmetic input is the reduction of J\"arviniemi \cite{J},
Ax's decision procedure \cite{Ax} and the Chebotarev density theorem.
The step specific to the zero-sum problem is the uniformity of the
equations in the characteristic. The same construction gives joint
densities for several dimensions and simultaneous extremizers in
arithmetic progressions.

\subsection{Empty lattice simplices}

The prime-spectrum problem arises directly in the geometry of empty
lattice simplices. Let $\Delta=\conv(v_1,\dots,v_{d+1})\subset\R^d$ be
a full-dimensional lattice simplex with no lattice points other than
its vertices, and define its quotient and cyclicity rank by
\[
 G_\Delta=\Z^d\Big/\sum_{i=2}^{d+1}\Z(v_i-v_1),
 \qquad
 \operatorname{cr}(\Delta)=\min\{|B|:\langle B\rangle=G_\Delta\}.
\]
Write $\ce(d)$ for the maximum of $\operatorname{cr}(\Delta)$ over
empty $d$-simplices, $\cp(d)$ for the maximum of
$\dim_{\Fp}G_\Delta[p]$ where $G[p]=\{g:pg=0\}$, and $p(d)$ for the
least prime attaining $\ce(d)=\max_p\cp(d)$ (taking $p(d)=2$ when the
maximum is zero).
The equality follows from the invariant factors of a finite abelian
group. Put
\[
 m_p(N)=\min\{t\ge0:M_p(t)\ge N\},\qquad
 \gamma=\sup_{\substack{p\ \mathrm{prime}\\ t\ge1}}M_p(t)^{1/t}.
\]

Abend and Schymura~\cite{AS} determined $\ce(d)$ through dimension
eight, asked whether the deficit $d-\ce(d)$ grows logarithmically, and
highlighted the difficulty of searching over primes when the normalized
volume of an empty simplex is unbounded. Passing to barycentric
coordinates exchanges unbounded volume for a $p$-hollow configuration
of $d+1$ labelled points (Proposition~\ref{orbit}), turning the rank
threshold $\mathcal P_{d,r}=\{p:\cp(d)\ge r\}$ into the prime spectrum
$\Sp_{d+1,d-r}$. In particular, dimension nine is governed completely
by the finite spectrum $\Sp_{10,3}$. We have $\ce(9)=5$ if and only if
$\Sp_{10,3}=\varnothing$, and $\ce(9)=6$ otherwise.

\begin{thm}[Rank and growth]\label{mainrank}
For every $d\ge1$ and prime $p$,
\begin{align}
 \cp(d)&=d-m_p(d+1),\label{dual}\\
 d-\lceil\log_2(d+1)\rceil
 &\le\ce(d)\le d-\lceil\log_4(d+1)\rceil .\label{bounds}
\end{align}
Moreover, with natural logarithms,
\[
 \lim_{d\to\infty}\frac{d-\ce(d)}{\log(d+1)}
   =\frac{1}{\log\gamma},\qquad 2.2202\le\gamma\le4 .
\]
\end{thm}

Identity~\eqref{dual} makes the connection suggested in
\cite[Remark~5.4]{AS} exact, and the asymptotic formula answers
\cite[Question~5.2]{AS}. In particular the deficit has logarithmic
order even when the primes attaining the maximum vary with $d$.

The proof of Theorem~\ref{mainalg} is in Section~\ref{prime}.
Sections~\ref{de} and \ref{dimfive} treat rational descent.
Section~\ref{rank} proves Theorem~\ref{mainrank} and gives consequences
for zero sums and lattice cones. Section~\ref{cutoff} shows that
$p\in\Sp_{10,3}$ implies $p\le8\,451\,880\,991$. The classification
and covers used in the proof are given in \ref{audit}. Supplement~S1
determines sharp incidence bounds, Supplement~S2 reports the search
through 53 and Supplement~S3 describes the second enumeration in
dimension five.

\section{Uniform interpolation and prime spectra}\label{prime}
\subsection{A bound independent of the prime}\label{mom}

We first bound the number of labels that can occur. The argument
uses the contraction of Zakharov \cite{Z} and a second contraction
as in Wu and Peng \cite[Section~2]{WP}, who give a bound in terms
of evaluation rank. We retain the bounds on individual exponents.
For $j\ge0$ put
\[
 D_j=D_j(p,t)=\#\{\alpha\in\{0,\dots,p-1\}^t:|\alpha|\le j\}.
\]
\begin{thm}[Finite bound]\label{moment}
For $t\ge1$ one has $M_p(t)\le D_{t-1}+1$. If $p$ is odd and $t\ge3$,
then
\begin{equation}\label{stronger}
                M_p(t)\le D_{t-1}\le\binom{2t-1}{t}.
\end{equation}
\end{thm}
\begin{proof}
Let $S$ be $p$-hollow with $n\ge1$ points. For functions $f_i:S\to\Fp$,
$i=1,\ldots,p-1$, consider
\[
 P(z)=
 \sum_{x_1,\dots,x_{p-1}\in S}
 \left(\prod_i f_i(x_i)\right)
 \prod_{j=1}^t\left[1-\left(z_j+\sum_i x_{ij}\right)^{p-1}\right].
\]
The product of brackets is a zero-sum indicator. Hence on $S$,
\begin{equation}\label{diag}
                        P(z)=\prod_i f_i(z).
\end{equation}
Suppose $\sum_{x\in S} f_i(x)x^\alpha=0$ whenever $|\alpha|<s_i$.
Every surviving monomial uses degree at least $s_i$ in block $x_i$,
so $\deg_z P\le t(p-1)-\sum_i s_i$. Each individual variable
has degree at most $p-1$. The moment conditions below degree $s_i$
have rank at most $D_{s_i-1}$, since $x_j^p=x_j$ on $\Fp$
reduces all higher exponents without increasing total degree.

First take all the functions equal to a single $f$ with vanishing
moments in degrees below $t$. Then $f^{p-1}$ is constant on $S$.
Any nonzero such $f$ is nowhere zero. Evaluation at any one point is
therefore injective on the moment kernel, giving $n\le D_{t-1}+1$.
This is Zakharov's argument \cite[Proposition~1.3]{Z}, retaining
the coordinate degree bounds.

Now let $p$ be odd and $t\ge3$. Suppose $n>D_{t-1}$ and choose
a nonzero $f$ in the kernel.
Take $p-2$ copies of $f$ and one function $g$ annihilating the
constant and linear moments. In \eqref{diag} the residual degree is
at most $t(p-1)-(p-2)t-2=t-2$. Multiplication by $f^{p-2}$ is
injective on the space of these $g$. Its image lies in the evaluation
space of dimension at most $D_{t-2}$. Consequently
\[
                       n-(t+1)\le D_{t-2}.
\]
In degree $t-1$ there are $t$ squarefree monomials and at least one
further admissible monomial, for example $z_1^2 z_2\cdots z_{t-2}$
with the product after $z_1^2$ empty when $t=3$. Thus
$D_{t-2}+t+1\le D_{t-1}$, a contradiction. Dropping the coordinate
bounds gives the final binomial coefficient.
\end{proof}

\subsection{A finite system valid in every characteristic}\label{torus}

Write $[N]=\{1,\ldots,N\}$. For a field $F$, a labelled tuple $Y=(y_1,\ldots,y_N)\in(F^t)^N$
has affine evaluation space
\[
 V(Y)=\{(\ell(y_1),\ldots,\ell(y_N)):\ell:F^t\to F
                  \text{ affine}\}\ \le F^N.
\]
The constant vector $\one$ belongs to this space. For $J\subseteq[N]$
of size $s\ge2$ write $V_J$ for its restriction to $J$. Define
\begin{align*}
 \Lambda_J &=\{a\in\Z^J:a_F\in V_J\},\\
 H_J &=\{x\in\T^J:a\cdot x=0\text{ in }\T\text{ for all }a\in\Lambda_J\},
 \qquad \T=\R/\Z,\\
 U_J &=\{x\in(0,1)^J:\textstyle\sum_i x_i<2\}\subset\T^J,
\end{align*}
where $a_F$ is the image under the canonical map to $F^J$. Say that
$Y$ is \emph{admissible over $F$} if
\begin{equation}\label{test}
                         H_J\cap U_J=\varnothing
             \qquad\text{for every }J\subseteq[N],\quad |J|\ge2.
\end{equation}
Since $\one\in\Lambda_J$, a representative in $H_J\cap U_J$
necessarily has sum one. Using the strict upper bound two in the
definition of $U_J$ makes it open in the ambient torus, which we
will need for the covering argument.
We also use this test for an abstract row space containing $\one$.
It is inherited by restriction, preserved by enlargement of the row
space and unchanged under extension of the field. The last statement
follows by solving the linear membership tests for $a_F$ over the
original field. Distinctness follows by testing two equal labels
against $(1/2,1/2)$ in characteristic zero and
$(1/p,1-1/p)$ in characteristic $p$. In the latter case the two
entries of any row in the pair lattice agree modulo $p$.

\begin{lem}\label{finitefield}
Over $\Fp$, admissibility is equivalent to being a labelling of a
$p$-hollow set of $N$ distinct points.
\end{lem}
\begin{proof}
Since $p\Z^J\subseteq\Lambda_J$, the group $H_J$ consists precisely
of $e/p\bmod1$ for $e\in V_J^\perp$. Extending $e$ by zero gives a
member of $V(Y)^\perp$. As $\one\in V_J$, the representative of
a point of $H_J\cap U_J$ has sum one, so its numerators give
positive multiplicities summing to $p$. Conversely the support of
any nonconstant labelled zero sum of length $p$ gives just such a
point. This explains why testing only $J=[N]$ would be insufficient.
\end{proof}

We next prove an effective form of the torus finiteness principle
of Lawrence \cite{Law} for these particular open sets.
For an integer matrix $A$ with $s$ columns put
$H(A)=\{x\in\T^s:Ax=0\bmod1\}$. The characters of $\T^s$ trivial
on $H(A)$ form exactly the \emph{integer} row lattice of $A$.
Indeed, Smith normal form reduces this assertion to cyclic groups
and free circle factors. Replacing the row lattice by its saturation
in general changes $H(A)$.

\begin{lem}[Finite covering list]\label{cover}
For each $s\ge2$ one can compute a finite list $\mathcal A_s$ of
integer matrices with $s$ columns such that each $H(A)$ on the list
is contained in $H(\one)$ and avoids $U_{[s]}$. Every closed
subgroup of $H(\one)$ avoiding $U_{[s]}$ lies in one of these groups.
\end{lem}
\begin{proof}
Start with the single row $\one$. At a node $A$ test whether
there exists a representative $x\in(0,1)^s$ with $\sum_i x_i=1$
and every entry of $Ax$ integral. The possible integer right hand sides
are finite, since each entry lies between the minimum and maximum
of its row. For each, maximize $\eta$ under $x_i\ge\eta$, $\eta\ge0$,
$\sum x_i=1$ and the given equations, discarding infeasible programs.
If no optimum is positive, record $A$ as
a leaf. Otherwise take a rational witness $x^0$ and a rational
$0<\delta<1/2$ whose open sup-norm torus ball about $x^0$ is in
$U_{[s]}$. For instance take $\delta=\frac12\min(1/s,\min_i x_i^0)$.

Choose an integer $m\ge1$ so large that
$(1-4\delta^2)^m<(2m+1)^{-s}$, and use the polynomial
\[
 K(x)=\prod_{i=1}^s
 \left(\frac{1+\cos(2\pi(x_i-x_i^0))}{2}\right)^m .
\]
Outside the ball at least one coordinate has circle distance
$u\ge\delta$. Since $\sin(\pi u)\ge2u$ for $0\le u\le1/2$,
there $K(x)\le(1-4\delta^2)^m$. On $H(A)$ normalized Haar measure
is invariant under translation by $x^0$. The unshifted polynomial
has nonnegative Fourier coefficients. Its constant coefficient gives
\[
 \int_{H(A)}K\ \ge\
 \left(4^{-m}\binom{2m}{m}\right)^s\ge(2m+1)^{-s}.
\]
On every closed avoiding subgroup $C\le H(A)$ the normalized
integral is strictly smaller. By character orthogonality each
integral sums the coefficients of $K$ whose frequencies annihilate
the respective group. The shifted coefficients agree with the
nonnegative unshifted ones on $H(A)^\perp$, because $x^0\in H(A)$.
Elsewhere their phases need not be positive. Since the two integrals
are unequal and $H(A)^\perp\subseteq C^\perp$,
some frequency $b\in C^\perp\setminus H(A)^\perp$ has a nonzero
coefficient in $K$. In particular $\|b\|_\infty\le m$.

Branch over the entire integer box except the current row lattice,
appending one row per child. Smith normal form tests membership
without any knowledge of $C$. Every child has strictly
larger row lattice. The ascending chain condition on submodules of
$\Z^s$ precludes an infinite path. A finitely branching tree with
no infinite path is finite. At each internal node every avoiding
subgroup under consideration lies in some child, proving coverage.
\end{proof}

\begin{thm}[Uniform equations]\label{equations}
For given $N,t$ one can produce a finite family of systems of integer
polynomial equations of degree at most two. Over every field $F$, their
solutions, projected to the $N$ point variables and united over the
family, are exactly the admissible tuples in $(F^t)^N$.
\end{thm}
\begin{proof}
For each $J$ of size at least two choose independently a matrix
$A_J\in\mathcal A_{|J|}$, identifying its columns with the labels
of $J$ in order. A choice for all supports gives one system.
For every row $a$ of $A_J$ introduce fresh coefficients $u_{J,a,k}$
and impose
\begin{equation}\label{interp}
 u_{J,a,0}+\sum_{k=1}^t u_{J,a,k} y_{ik}=a_i
 \qquad(i\in J).
\end{equation}
The equations assert $a\in\Lambda_J$. By the integer annihilator
identity this is, for all the rows together, exactly $H_J\le H(A_J)$.
The identity applies also to $\Lambda_J$, a finitely generated
subgroup of $\Z^J$. Lemma~\ref{cover} proves the assertion.
\end{proof}

A related use of affine interpolation to transfer zero-sum
constraints appears in the proof of Lemma~4.1 of Han and Zhang
\cite{HZ}. Here the covering list depends only on support size.
It yields a finite disjunction valid over every prime field,
including the small characteristics.
For a question of existence with $N\ge t+1$ one may impose an
affine frame. Enlarge $V(Y)$ to dimension $t+1$ by adjoining
arbitrary independent rows, which preserves \eqref{test}.
Choose a basis starting with $\one$ and permute the labels of an
affine basis to the front. An affine coordinate change makes these
points $0,e_1,\ldots,e_t$. This normalization will also be useful
in the finite searches.

\subsection{Computability and distribution of primes}\label{alg}

\begin{prop}[Decision procedure]\label{decision}
For $N\ge1$ and $t\ge0$ the set $\Sp_{N,t}$ is infinite if and only
if an admissible $N$-tuple exists in $\K^t$. One can decide this
alternative and compute the entire set in the finite case.
\end{prop}
\begin{proof}
Apply Theorem~\ref{equations}. For each resulting system
$f_1=\dots=f_m=0$, a Gr\"obner basis over $\Q$ decides whether the
ideal contains $1$. By the Nullstellensatz this is equivalent to
infeasibility over $\K$.

In the infeasible case clear denominators in an ideal membership
certificate to obtain
\[
           0\ne D=\sum_i q_i f_i\in\Z,\qquad q_i\in\Z[X].
\]
Such a certificate can also be found by increasing the degree
bound on the multipliers and solving linear equations over $\Q$.
Only prime divisors of $D$ can support solutions. If all systems are
infeasible, take the union of the finite lists and test each prime
exactly by enumeration.

In the feasible case a solution is defined over a number field
$\Q(\theta)$ with integral primitive element $\theta$. All its
coordinates lie in $\Z[\theta,1/B]$ for some nonzero integer $B$.
For any prime $p\nmid B$ at which the monic minimal polynomial $g$
has a root, evaluation at that root defines a homomorphism to $\Fp$,
hence gives a solution. Infinitely many such primes exist. Indeed,
after an integer translation suppose $a=g(0)\ne0$. If only the
primes dividing a fixed product $P$ divided any nonzero value of $g$,
the integer $g(aPm)/a\equiv1\bmod P$ could have no prime divisor.
Its absolute value grows without bound, a contradiction.
\end{proof}

To compute $\ce(d)$ use \eqref{threshold}, proved in Section~\ref{rank}, and test $r=d,d-1,\ldots,0$
until the first nonempty spectrum. Enumerate primes in order for
this threshold to get $p(d)$. Both searches terminate, since the rank
zero spectrum is all primes and the selected spectrum is nonempty.
For $t\ge1$ the uniform bound $1+\binom{2t-1}{t}$ in
Theorem~\ref{moment} leaves only finitely many $N$ to test.
Testing nonemptiness gives $M(t)$, and testing infinitude gives
$W(t)$. For $t=0$ both equal one. In particular
\begin{equation}\label{W}
 W(t)=\max\{N:\text{there is an admissible }N\text{-tuple in }\K^t\}.
\end{equation}
Here we use that a bounded integer sequence takes its upper limit
infinitely often.

\begin{proof}[Proof of Theorem~\ref{mainalg}]
By Lemma~\ref{finitefield} and Theorem~\ref{equations} the spectrum
is a finite union of prime solvability sets of systems of polynomial
equations over $\Z$. The univariate representation recorded in
J\"arviniemi \cite[Theorem~1.2]{J} applies to each system. Multiplying
the polynomials represents the union, with $1$ for an empty union
and $X$ for a system with no equations. This equivalence holds at
every prime.

To find a representing polynomial, enumerate integer polynomials
by increasing bounds on their degrees and coefficient magnitudes.
For a candidate $D$ compare $\exists x\,D(x)=0$ with the disjunction
of the existential sentences obtained from \eqref{interp}.
By Ax \cite[Theorem~12]{Ax}, the
symmetric difference is effectively equivalent, outside a computable
finite set of primes, to a Boolean combination of univariate root
conditions. Zero polynomials and nonzero constants can be dealt with
directly. For the other polynomials, pass to primitive squarefree
parts over $\Q$, excluding the primes affected by denominators,
contents or leading coefficients. Use the splitting field $K$ of
their product and exclude also ramified primes and those dividing
the discriminant of the squarefree part of the product.

For each remaining prime choose a prime of $K$ above $p$.
All roots are integral there, and reduction preserves their
distinctness. A reduced root belongs to $\Fp$ exactly when it is
fixed by $x\mapsto x^p$, equivalently when the chosen Frobenius
element fixes the original root. Thus the Boolean combination selects a
union of conjugacy classes in $\Gal(K/\Q)$. A nonempty union occurs
infinitely often by Chebotarev. If the union is empty, test the
excluded primes directly. This decides equality at \emph{all}
primes, so enumeration terminates. The group action is effective,
for instance by successive factorization over number fields,
construction of a primitive element and enumeration of its images
in $K$.

Finally take $K$ to split $D_{N,t}$ alone, $G=\Gal(K/\Q)$, and
$\Omega$ its set of distinct roots. For nonconstant $D_{N,t}$
Chebotarev gives directly
\begin{equation}\label{frobdensity}
 \lim_{X\to\infty}\frac{\#\{p\le X:p\in\Sp_{N,t}\}}{\pi(X)}
  =\frac{|\{\sigma\in G:\exists\omega\in\Omega,\
                                  \sigma\omega=\omega\}|}{|G|},
\end{equation}
where $\pi(X)$ counts primes up to $X$. The zero polynomial
represents all primes and a nonzero constant represents its prime
divisors. In all cases a density of zero or one means respectively
finiteness or cofiniteness. Testing the excluded primes finishes the
proof.
\end{proof}

\begin{cor}[Monotonicity at fixed dimension]\label{monotone}
For any given $d$ it is decidable whether $p\mapsto\cp(d)$ is
nondecreasing. In case of failure an inversion can be exhibited.
\end{cor}
\begin{proof}

Monotonicity is equivalent to each threshold set being empty or a
final segment of the primes. Nonempty finite sets and infinite sets
with infinite complement fail this test. For a cofinite set inspect
all primes through the largest exception, treating an empty complement
separately. If a violation exists, enumeration of ordered prime pairs
by increasing larger prime finds it.
\end{proof}

This addresses the fixed-dimension decision problem associated to
\cite[Question~5.7]{AS}. The universal quantifier over dimensions
remains. No useful complexity estimate follows from these algorithms.

\begin{cor}[Joint distributions]\label{joint}
For any finite list of dimensions, the joint values of $M_p(t)$
and $\cp(d)$ have computable rational densities. Every pattern
occurring infinitely often has positive density. The simultaneous
equalities $M_p(t)=W(t)$ for finitely many prescribed $t$ hold on
a set of positive density. In particular
\[
                         W(a+b)\ge W(a)W(b).
\]
\end{cor}
\begin{proof}
Each pattern is a Boolean combination of finitely many threshold
tests. Computing the action in a common splitting field as above
gives its density, positive whenever the pattern occurs infinitely
often. For the simultaneous equalities, choose algebraic solutions
for the maxima in \eqref{W}. Combine all the equations with disjoint
variables. Proposition~\ref{decision}'s reduction argument applies to
this single system, so infinitely many primes work simultaneously.
For each prescribed $t$ only finitely many primes have
$M_p(t)>W(t)$. Removing their finite union gives the simultaneous
equalities. Taking products at these primes gives the inequality.
\end{proof}

\begin{cor}[Simultaneous maxima in a progression]\label{progression}
For any finite set of dimensions $T$ and integer $m\ge1$ the primes
$p\equiv1\pmod m$ attaining $M_p(t)=W(t)$ for all $t\in T$ have
computable positive density among all primes.
\end{cor}
\begin{proof}
Choose a common finite Galois extension $K$ containing the coordinates
and interpolation coefficients of an algebraic extremizer in each
dimension and a primitive $m$th root of unity $\zeta_m$. Every
completely split prime outside a finite set qualifies, so the density
is at least $1/[K:\Q]$. Compute it exactly by intersecting the
Frobenius conditions of Corollary~\ref{joint} with trivial action
on $\Q(\zeta_m)$ in a common splitting field.
\end{proof}

\section{Rational descent in low dimensions}\label{de}
\subsection{Rational labels and free rows}\label{sec:rows}

We now compare the maximum in \eqref{W} with the same problem over
$\Q$. It is important to distinguish $\Lambda_J$ from the restriction
of $\Lambda_{[N]}$. A rational row on a subset may admit a lift in the full
evaluation space without admitting a rational lift there.

\begin{lem}[Rational configurations]\label{rational}
A rational tuple is admissible if and only if it lists without
repetition the vertices of a hollow polytope in Zakharov's sense.
Consequently
\begin{equation}\label{order}
             L(t)\le\liminf_{p\to\infty}M_p(t)\le W(t)\le M(t).
\end{equation}
\end{lem}
\begin{proof}
For $J$ let $Q_J$ be the rational matrix with columns $(1,y_i)$,
$i\in J$. The lattice $\Lambda_J$ is the intersection of its
rational row space with $\Z^J$, hence is saturated. A basis of this
lattice extends to a basis of $\Z^J$. Thus $x\bmod\Z^J$ belongs to
$H_J$ exactly when there exists $z\in\Z^J$ with $Q_Jx=Q_Jz$.
Indeed, one can prescribe on the basis of $\Lambda_J$ the integer
pairings of $z$ with those rows to be the pairings of $x$ and extend
arbitrarily on the complementary basis.

For $x\in H_J\cap U_J$ the constant row forces $\sum_{i\in J}x_i$
to be an integer strictly between zero and two. Thus the
intersection is nonempty precisely when a point has the two representations
\begin{equation}\label{two}
 \sum_{i\in J}x_i y_i=\sum_{i\in J} z_i y_i,\qquad
 x_i>0,\quad\sum_i x_i=\sum_i z_i=1,\quad z_i\in\Z .
\end{equation}
Duplicates are excluded by the pair test. A nonvertex label violates
\eqref{test} by taking a convex representation of it by other labels,
mixing that representation with positive weight on the label itself,
and using the label alone for the integer representation.

For distinct vertices the point of \eqref{two} is not a vertex,
and its minimal face contains every vertex in $J$ by positivity.
It is an integer affine combination of vertices of that face.
Conversely a relative interior point of a positive-dimensional face
has a representation with positive weights on every vertex of the
face. To see this, subtract a sufficiently small positive multiple of
their barycentre and rescale within the face. Thus a violation of the
hollow condition gives \eqref{two} on that face.

A rational admissible tuple lifts to a rational solution to its chosen
system in \eqref{interp}. For each required integer row, the affine
coefficient system is rational linear and consistent, so rational
Gaussian elimination gives a rational coefficient vector. Reduction works away from the finite set of
denominator primes. This also proves the lower bound in \eqref{order},
as in \cite[Proposition~1.5]{Z}.
\end{proof}

From now on $Y$ is an admissible tuple over $\K$ with $N\ge2$,
$V=V(Y)$, and
\[
 R_0=V\cap\Q^N,\qquad
 k+1=\dim_{\K}V,\qquad h+1=\dim_{\Q}R_0,\qquad l=k-h .
\]
The rank of a matrix of rational rows is unchanged on extending
scalars to $\K$, as witnessed by its minors. Thus $h\le k\le t$.
Also $h\ge1$. Indeed if $h=0$ the only integral rows on
the full support are multiples of $\one$, and the constant vector
$(1/N,\ldots,1/N)$ violates \eqref{test}.

\begin{lem}[One free row]\label{freerow}
If $l\le1$, there exists an admissible rational $N$-tuple in $\Q^k$.
More precisely one can realize over $\Q$ the same finite collection
of integer interpolation requirements as for $V$.
\end{lem}
\begin{proof}
Choose one successful system from Theorem~\ref{equations}. Write
$R=R_0\otimes_{\Q}\K\subseteq V$. When $l=0$, a rational basis of
$R_0$ starting with $\one$ realizes the system, since consistency
of rational linear equations is unchanged by field extension.

When $l=1$, write $V=R+\K u$. For every row $a$ required on $J$
with $a\notin R|_J$ we have
\begin{equation}\label{lin}
       u|_J\in R|_J+\K a,\qquad u|_J\notin R|_J.
\end{equation}
Conversely these conditions imply that $a\in R|_J+\K(u|_J)$, by
solving for the nonzero coefficient of $a$. The inclusions in
\eqref{lin} cut out a linear subspace defined over $\Q$. Inside
it each forbidden subspace is proper, since the original $u$
avoids it. We may also exclude $R$ itself. A finite-dimensional vector space over an infinite field
is never the union of finitely many proper linear subspaces.
Indeed, a product of nonzero linear forms vanishing on those
subspaces is a nonzero polynomial. Choose a rational vector $u'$
in the allowed set. All requirements now hold over $\Q$,
including those already in $R|_J$. A basis beginning with $\one$
for $R_0+\Q u'$ gives the desired tuple.
\end{proof}

\begin{prop}[Simultaneous rationality of the lifts]\label{lifts}
Fix a successful system in \eqref{interp}, let $R$ be as above,
and let the $l$ rows of $U$ complete a basis of $R$ to one of $V$.
For every support $J$ put
\[
  T_J:\K^l\longrightarrow\K^J/(R|_J),\qquad
  c\longmapsto c^{\mathsf T}U|_J\bmod R|_J .
\]
Let $A'_J$ be the span in this quotient of the prescribed integer
rows on $J$. Choose subspaces $E_J\subseteq\K^l$ on which
$T_J$ induces isomorphisms onto $A'_J$. If a single change of
basis makes all the $E_J$ rational, then the system has a rational
realization in dimension $k$ containing the rows of $R_0$.

In particular, for $l=2$ this holds if the chosen subspaces
include at most three distinct lines, or, more generally, if all
cross-ratios of four distinct chosen lines are rational.
\end{prop}
\begin{proof}
The subspaces exist by lifting a basis of each $A'_J$. For any
$G\in\operatorname{GL}_l(\K)$, replacing
$E_J$ by $G E_J$ for every $J$ and $U$ by $(G^{-1})^{\mathsf T}U$
preserves the evaluations of corresponding coefficient vectors.
We can therefore assume that all $E_J$ are defined over $\Q$.
Let $U'$ be a variable matrix of the same size as $U$. The
inclusions
\[
      c^{\mathsf T}U'|_J\bmod R|_J\in A'_J
                      \qquad(c\in E_J)
\]
are rational linear equations, by using rational bases of $E_J$
and of the annihilator of $A'_J$ in the quotient dual. They cut
out a rational vector space containing $U$. On this space require
full rank of each map from $E_J$ to $A'_J$ and independence of the
$l$ rows modulo $R$. For each rank condition take one minor
nonzero at $U$. Their product is a rational polynomial nonzero
somewhere on the space. Parametrizing by a rational basis and
using that $\Q$ is infinite gives a rational $U'$ avoiding its zero
set. The resulting row space realizes all required rows, and hence
is admissible.

For $l=2$ only the lines require a choice of coordinates. Three
distinct lines can be sent to $\infty,0,1$ on the projective line.
In this coordinate every further line has a cross-ratio as its
coordinate. With fewer than three lines complete the list
arbitrarily before normalizing.
\end{proof}

Thus a failure of rational realization with two free rows requires
an irrational cross-ratio for \emph{every} choice of lifts for the
given system. A single irrational cross-ratio in a particular lift
does not decide rational realizability.

\subsection{Projection bounds and descent in dimension four}\label{sec:project}
\begin{lem}[The rational projection]\label{projection}
Choose a basis of $R_0$ beginning with $\one$ and write its columns
as $(1,b_i)$ with $b_i\in\Q^h$. Normalize the affine lattice generated
by the $b_i$ to $\Z^h$. Then
\begin{enumerate}[label=\textup{(\roman*)}]
\item $B=\conv\{b_i:1\le i\le N\}$ is full dimensional and has no
interior lattice point.
\item Any affine $j$-flat in the projection contains at most $W(l+j)$
labels, counted with their multiplicities.
\end{enumerate}
\end{lem}
\begin{proof}
Full dimension follows from row rank. The differences of rational
points generate a lattice in their span, so normalization is a
rational affine change. If an interior lattice point existed, it
would have a convex representation with strictly positive weights
on all labels, even if some $b_i$ coincide. It also has an integer
affine representation by the normalization. Every
$a\in\Lambda_{[N]}$ is a rational affine evaluation on the $b_i$,
so its pairing with the positive weights equals its pairing with
the integer coefficients. This gives a point of
$H_{[N]}\cap U_{[N]}$, a contradiction.

For the nonempty set $J$ of labels on a flat, the matrix of columns
$(1,b_i)$, $i\in J$, has real rank at most $j+1$. Its entries are
rational, so $\dim_{\K}(R|_J)\le j+1$ even if the flat was chosen
over $\R$. The remaining $l$ rows add at most $l$ to the rank.
A basis of $V|_J$ starting with $\one$ gives an admissible tuple
by restriction, since its row space on every subset of $J$ is
unchanged. Pad with zero coordinates if necessary and apply
\eqref{W} in dimension $l+j$.
\end{proof}

For completeness we record the elementary planar fact needed below.
Lattice width one means containment between consecutive integral
levels of a primitive integral linear form.

\begin{lem}\label{planar}
A full-dimensional lattice polygon with no interior lattice point
has width one or is unimodularly equivalent to
$2\Delta_2=\conv(0,2e_1,2e_2)$.
\end{lem}
\begin{proof}
Suppose an edge has lattice length $a\ge2$. Put its endpoints at
$(0,0),(a,0)$ and choose a highest vertex $(b,q)$ above it. If
$q=1$ the width is one. Otherwise the triangle on these vertices
cuts the line of height one in an interval of length
$a(1-1/q)\ge1$. Its open interval cannot contain an integer.
Hence $a=q=2$ and $b$ is even. A shear gives $2\Delta_2$.
All three of its edge midpoints are lattice points. Any strict
convex enlargement across an edge makes that edge's midpoint
interior, which is impossible.

If every edge is primitive, no two vertices can have the same
parity, since their midpoint would be a lattice point on an edge or
in the interior. There are at most four vertices. By Pick's theorem
a triangle here is unimodular and a quadrilateral splits along a
diagonal into two unimodular triangles. Put that diagonal at
$0,e_1$ and the other vertices at $(0,1)$ and $(b,-1)$ by a
unimodular change. The diagonals cross in their interiors, giving
$0<b<2$. Thus $b=1$ and the quadrilateral has width one.
\end{proof}

\begin{prop}[A bound for low dimensional projections]\label{projbound}
If $h=1$ then $N\le2W(k-1)$. If $h=2$ then
\[
 N\le\max\left\{2W(k-1),
       \left\lfloor\tfrac32\big(W(k-1)+W(k-2)\big)\right\rfloor\right\}.
\]
\end{prop}
\begin{proof}
An interval without interior lattice points has length one in the
normalized lattice. In every width-one case the labels lie on two
parallel hyperplanes, so Lemma~\ref{projection} applies twice.
In the remaining case of Lemma~\ref{planar}, the projected points
are among three corners and three edge midpoints. Write $A$ for
the total multiplicity at the corners and $D$ for that at the
midpoints. Counting on the three edges and then at the midpoints
gives
\[
                2A+D\le3W(k-1),\qquad D\le3W(k-2).
\]
Adding and dividing by two proves the assertion.
\end{proof}

\subsection{Small configurations and descent through dimension four}

\begin{lem}[Twenty points and a section]\label{twenty}
Let
\[
 V_4=\{(\pm1,\pm1,\pm1,0)\}
   \ \cup\ \{\pm e_i\pm e_4:1\le i\le3\}\subset\Z^4
\]
with independent signs. This set is the vertex set of a hollow
polytope. Its reduction is $p$-hollow for every odd prime $p$.
The same assertions hold in dimension three for the nine labels in
$V_4\cap\{x_1+x_2+x_3=1\}$ after deleting the third coordinate.
\end{lem}
\begin{proof}
For the symmetric construction of \cite[Lemma~7.1]{E}, a single
parity argument treats both kinds of hollowness.
Suppose $y$ is a convex combination with strictly positive weights
on a nonempty subset $J\subseteq V_4$ and is also an integer affine
combination of $J$, or the integral average of an odd multiset
with support exactly $J$. In either case $y\in\{-1,0,1\}^4$. Any integral
linear form odd on $J$ is odd at $y$, by the affine identity or
by multiplying the average by its odd denominator.

Since $x_1+x_2+x_3$ is odd on $V_4$, some $y_i=\pm1$ with $i\le3$.
Positivity fixes $x_i=y_i$ on all of $J$. On this slice the form
$x_j+x_4$ is odd for \emph{each} $j\le3$ different from $i$.
If $y_4\ne0$, its sign is also fixed, leaving only one point.
If $y_4=0$, both remaining $y_j$ are odd and hence both are fixed
at their signs, again leaving one point. This rules out a nonvertex label by
representing it as a convex combination of other labels and mixing
in the label itself. It also rules out any nonvertex integer affine
point of a minimal face, since a relative interior point has a
positive representation on the vertices of that face. For odd
primes, apply the same argument to the average of a zero sum of
length $p$. The reductions are distinct. The indicated section consists of six
points of the second kind and three of the first. The deleted
coordinate is recovered by the integral affine formula
$x_3=1-x_1-x_2$, valid also after reduction.
\end{proof}

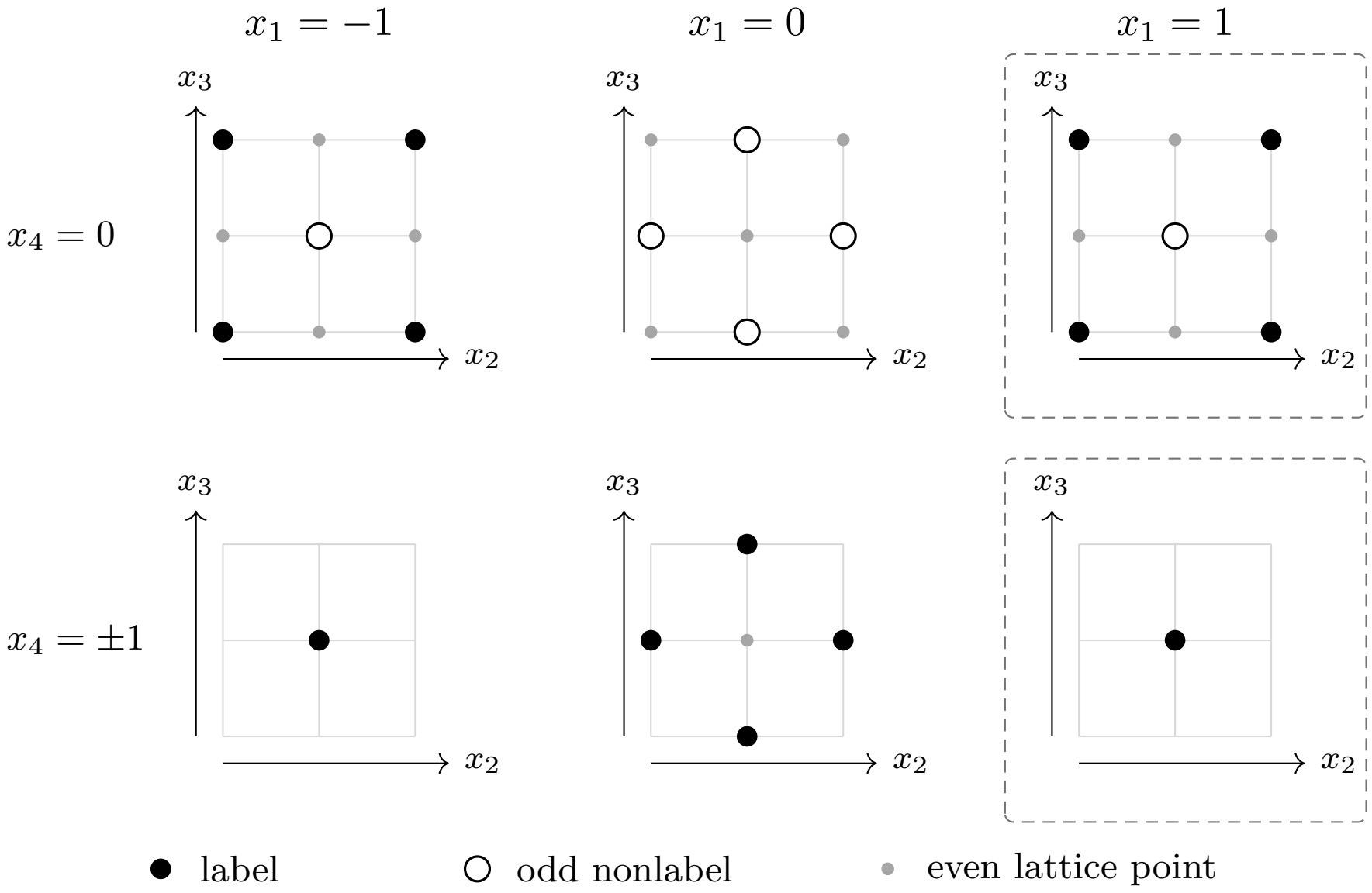
\begin{figure}[htbp]
\centering
\begin{tikzpicture}[x=1cm,y=1cm,font=\small]
\node[] at (2.65000,0.75000) {$x_1=-1$};
\begin{scope}[shift={(2.65000,-1.05000)},x=.82cm,y=.82cm]
\draw[black!15,step=1] (-1,-1) grid (1,1);
\fill (-1.00000,-1.00000) circle (2.5pt);
\fill[black!35] (-1.00000,0.00000) circle (1.55pt);
\fill (-1.00000,1.00000) circle (2.5pt);
\fill[black!35] (0.00000,-1.00000) circle (1.55pt);
\draw[semithick,fill=white] (0.00000,0.00000) circle (3pt);
\fill[black!35] (0.00000,1.00000) circle (1.55pt);
\fill (1.00000,-1.00000) circle (2.5pt);
\fill[black!35] (1.00000,0.00000) circle (1.55pt);
\fill (1.00000,1.00000) circle (2.5pt);
\draw[thin,->] (-1,-1.28)--(1.35,-1.28) node[right,font=\scriptsize] {$x_2$};
\draw[thin,->] (-1.28,-1)--(-1.28,1.35) node[above,font=\scriptsize] {$x_3$};
\end{scope}
\begin{scope}[shift={(2.65000,-4.50000)},x=.82cm,y=.82cm]
\draw[black!15,step=1] (-1,-1) grid (1,1);
\fill (0.00000,0.00000) circle (2.5pt);
\draw[thin,->] (-1,-1.28)--(1.35,-1.28) node[right,font=\scriptsize] {$x_2$};
\draw[thin,->] (-1.28,-1)--(-1.28,1.35) node[above,font=\scriptsize] {$x_3$};
\end{scope}
\node[] at (6.30000,0.75000) {$x_1=0$};
\begin{scope}[shift={(6.30000,-1.05000)},x=.82cm,y=.82cm]
\draw[black!15,step=1] (-1,-1) grid (1,1);
\fill[black!35] (-1.00000,-1.00000) circle (1.55pt);
\draw[semithick,fill=white] (-1.00000,0.00000) circle (3pt);
\fill[black!35] (-1.00000,1.00000) circle (1.55pt);
\draw[semithick,fill=white] (0.00000,-1.00000) circle (3pt);
\fill[black!35] (0.00000,0.00000) circle (1.55pt);
\draw[semithick,fill=white] (0.00000,1.00000) circle (3pt);
\fill[black!35] (1.00000,-1.00000) circle (1.55pt);
\draw[semithick,fill=white] (1.00000,0.00000) circle (3pt);
\fill[black!35] (1.00000,1.00000) circle (1.55pt);
\draw[thin,->] (-1,-1.28)--(1.35,-1.28) node[right,font=\scriptsize] {$x_2$};
\draw[thin,->] (-1.28,-1)--(-1.28,1.35) node[above,font=\scriptsize] {$x_3$};
\end{scope}
\begin{scope}[shift={(6.30000,-4.50000)},x=.82cm,y=.82cm]
\draw[black!15,step=1] (-1,-1) grid (1,1);
\fill (-1.00000,0.00000) circle (2.5pt);
\fill (0.00000,-1.00000) circle (2.5pt);
\fill[black!35] (0.00000,0.00000) circle (1.55pt);
\fill (0.00000,1.00000) circle (2.5pt);
\fill (1.00000,0.00000) circle (2.5pt);
\draw[thin,->] (-1,-1.28)--(1.35,-1.28) node[right,font=\scriptsize] {$x_2$};
\draw[thin,->] (-1.28,-1)--(-1.28,1.35) node[above,font=\scriptsize] {$x_3$};
\end{scope}
\node[] at (9.95000,0.75000) {$x_1=1$};
\begin{scope}[shift={(9.95000,-1.05000)},x=.82cm,y=.82cm]
\draw[black!15,step=1] (-1,-1) grid (1,1);
\fill (-1.00000,-1.00000) circle (2.5pt);
\fill[black!35] (-1.00000,0.00000) circle (1.55pt);
\fill (-1.00000,1.00000) circle (2.5pt);
\fill[black!35] (0.00000,-1.00000) circle (1.55pt);
\draw[semithick,fill=white] (0.00000,0.00000) circle (3pt);
\fill[black!35] (0.00000,1.00000) circle (1.55pt);
\fill (1.00000,-1.00000) circle (2.5pt);
\fill[black!35] (1.00000,0.00000) circle (1.55pt);
\fill (1.00000,1.00000) circle (2.5pt);
\draw[thin,->] (-1,-1.28)--(1.35,-1.28) node[right,font=\scriptsize] {$x_2$};
\draw[thin,->] (-1.28,-1)--(-1.28,1.35) node[above,font=\scriptsize] {$x_3$};
\end{scope}
\draw[densely dashed,black!55,rounded corners=2pt] (8.50000,-2.60000) rectangle (11.58000,0.50000);
\begin{scope}[shift={(9.95000,-4.50000)},x=.82cm,y=.82cm]
\draw[black!15,step=1] (-1,-1) grid (1,1);
\fill (0.00000,0.00000) circle (2.5pt);
\draw[thin,->] (-1,-1.28)--(1.35,-1.28) node[right,font=\scriptsize] {$x_2$};
\draw[thin,->] (-1.28,-1)--(-1.28,1.35) node[above,font=\scriptsize] {$x_3$};
\end{scope}
\draw[densely dashed,black!55,rounded corners=2pt] (8.50000,-6.05000) rectangle (11.58000,-2.95000);
\node[anchor=west,font=\footnotesize] at (-0.15000,-1.05000) {$x_4=0$};
\node[anchor=west,font=\footnotesize] at (-0.15000,-4.50000) {$x_4=\pm1$};
\fill (1.3,-6.45) circle(2.5pt);
\node[anchor=west,font=\footnotesize] at (1.50000,-6.45000) {label};
\draw[semithick,fill=white] (4.0,-6.45) circle(3pt);
\node[anchor=west,font=\footnotesize] at (4.20000,-6.45000) {odd nonlabel};
\fill[black!35] (7.5,-6.45) circle(1.55pt);
\node[anchor=west,font=\footnotesize] at (7.70000,-6.45000) {even lattice point};
\end{tikzpicture}
\caption{We enumerate the $41$ lattice points of $\operatorname{conv} V_4$ (the lower row represents two identical layers). The black points are the $20$ labels. The six open circles are precisely the nonlabels that survive the first parity test, $x_1+x_2+x_3\equiv1\pmod2$. In the exposed slice $x_1=1$ (dashed frames), the two further tests $x_2+x_4\equiv x_3+x_4\equiv1\pmod2$ retain exactly the six vertices of a square bipyramid. The same holds in the other five exposed slices $x_i=\pm1$, $i\le3$, by signed coordinate permutations. Thus one sees why the first parity test alone is insufficient and why the second tests force a constant average.}
\label{fig:v4-parity-audit}
\end{figure}

The successive parity restrictions are illustrated in Figure~\ref{fig:v4-parity-audit}. In the nine-point section, the layer $x_4=-1$ projects to $(0,0),(1,0),(0,1)$ in the first two coordinates, and the layer $x_4=0$ is nonempty. Thus the nine labels span dimension three over $\mathbb F_3$. Taking $N=9$ and $t=3$ in \eqref{block} below gives an empty
eight-simplex with quotient $(\Z/3)^5$ and normalized volume $243$.

\begin{prop}\label{main4}
For $1\le t\le4$ one has $W(t)=L(t)$.
\end{prop}
\begin{proof}
The segment and the unit square give $L(1)=W(1)=2$ and
$L(2)=W(2)=4$ by \eqref{order} and Theorem~\ref{moment}.
The needed geometric inputs are
\begin{equation}\label{external}
                    L(3)=9,\qquad L(4)\ge20 .
\end{equation}
Lemma~\ref{twenty} proves both lower bounds. For their history see \cite[discussion of Proposition~1.5 and
Conjecture~1.6]{Z}. The three-dimensional upper bound is also
checked in \ref{audit}.

Take an admissible tuple attaining $W(t)$. If $l\le1$,
Lemmas~\ref{freerow} and \ref{rational} give $W(t)\le L(t)$.
Otherwise $h\le t-2$. When $t=3$ this forces $h=1$ and $N\le8$,
contradicting \eqref{order} and \eqref{external}. Thus $W(3)=9$.
When $t=4$ the two possibilities $h=1,2$ give, by monotonicity of
$W$ in dimension and Proposition~\ref{projbound},
\[
         N\le\max\{2\cdot9,\lfloor3(9+4)/2\rfloor\}=19 .
\]
This contradicts $W(4)\ge L(4)\ge20$. Thus $W(4)=L(4)$.
\end{proof}

\begin{rem}
The equality $W(4)=L(4)$, and hence stabilization in dimension four,
was proved first by Peng and Wu \cite{PW4}, who also show
$L(4)\le32$. Once $W(3)=9$ and $L(4)\ge20$ are known, the independent
argument above uses only the rational projection and the planar
incidence bound.
\end{rem}

\subsection{Covering the projection}
Suppose $W(t)>L(t)$ and take an extremizing tuple
in \eqref{W}. Lemma~\ref{freerow} forces $l\ge2$.
For its normalized projection $B$ of dimension $h\le t-2$ take
any finite family of rational affine flats $F_i\subseteq\R^h$ and
nonnegative weights $\lambda_i$ satisfying
$\sum_{i:b\in F_i}\lambda_i\ge1$ for every $b\in B\cap\Z^h$.
Then Lemma~\ref{projection} implies
\begin{equation}\label{weighted}
              L(t)< W(t)\le
              \sum_i\lambda_i W(t-h+\dim F_i).
\end{equation}
This follows by summing the covering inequalities over labels and
using $l\le t-h$. It reduces the search for an obstruction to
projections for which every such covering has large cost.
For instance, assuming $W(t-1)=L(t-1)$, a projection of width one
is impossible. Its two parallel levels cost $2L(t-1)\le L(t)$,
where the last inequality follows by taking a rational hollow
polytope times the unit segment. An integer affine point in a face
of the product has last coordinate $0$ or $1$ and the remaining
coordinates are tested in the corresponding copy of the polytope.
This leaves the higher-width projections as the obstruction to
this induction.

\subsection{Rational realization on selected subsets}\label{sec:local}

The rational rows of a restriction can be more numerous than the
restrictions of the global rational rows. We use this distinction to
impose compatibility on large subsets, and to localize any remaining
violation to a smaller one. The argument is a characteristic-zero
version of the gluing argument of Wu and Peng \cite[Section~6]{WP}.
We allow intermediate subsets on which only the rational rows need
to be preserved.

For $\varnothing\ne I\subseteq[N]$ write
\[
 V_I=V|_I,\quad B_I=V_I\cap\Q^I,\quad
 k_I=\dim_{\K} V_I-1,\quad h_I=\dim_{\Q}B_I-1,\quad
 e_I=k_I-h_I .
\]
Call $e_I$ the \emph{deficiency} of $I$, and write
$\widehat B_I=\operatorname{span}_{\K}B_I$. We say that $I$ is
\emph{rational} if $e_I=0$. Fix independent rational base rows $P$
including $\one$ and complete them to a basis of $V$ by the rows of a
matrix $U$ with $s$ rows. The base need not contain all rational rows.
Define
\begin{equation}\label{eq:coeff}
 C_I=\{c\in\K^s:c^{\mathsf T}U|_I\in\widehat B_I\}.
\end{equation}
The map to $V_I/\widehat B_I$ is surjective, so
$\operatorname{codim} C_I=e_I$. Also $C_I\subseteq C_J$ if $J\subseteq I$.

\begin{lem}[Compatible restrictions]\label{glue}
Let $\mathcal I$ be a family of nonempty subsets of $[N]$.
Designate a subfamily $\mathcal T$ of terminal subsets with
$e_I\le1$ for $I\in\mathcal T$.
Suppose one linear change of coordinates on $\K^s$ makes all
$C_I$, $I\in\mathcal I$, rational. There is a rational matrix $U'$
such that the row space $V'$ of $(P;U')$ over $\Q$ has dimension
$\dim_{\K}V$ and satisfies
\[
 B_I\subseteq V'|_I\quad(I\in\mathcal I),\qquad
 B_J\subseteq V'|_J\quad(\varnothing\ne J\subseteq I,\ I\in\mathcal T).
\]
\end{lem}
\begin{proof}
Pair the coordinate change $c\mapsto Mc$ with
$U\mapsto(M^{-1})^{\mathsf T}U$. Thus each selected $C_I$ has a
rational basis. For every vector $c$ of this basis impose the
rational linear condition
$c^{\mathsf T}U'|_I\in\widehat B_I$. Require that these rows and
$P|_I$ together span $\widehat B_I$. They do so at $U$, since
every vector in $\widehat B_I$ is a linear combination of base and
height rows, with coefficient vector on the heights in $C_I$.
Keep a maximal minor nonzero at $U$ for each such condition and
one for the rank of the whole matrix.

If $e_I=0$, then for every nonempty $J\subseteq I$ we have
$B_J=B_I|_J$ by rational linear algebra. Now let $I\in\mathcal T$
have $e_I=1$ and fix $v\in\Q^s\setminus C_I$. On each $J\subseteq I$
such that $B_J$ strictly contains $B_I|_J$, we have
\[
 \widehat B_J=V_J=\widehat B_I|_J+\K v^{\mathsf T}U|_J.
\]
Indeed the last summand can increase dimension by at most one.
Impose $v^{\mathsf T}U'|_J\in\widehat B_J$ and retain a nonzero minor
witnessing independence modulo $\widehat B_I|_J$.

The original matrix satisfies all linear conditions and makes the
product of the chosen minors nonzero. On the rational linear
solution space the product is therefore a nonzero polynomial.
As in Proposition~\ref{lifts} it is nonzero at some rational point.
The resulting $U'$ has the asserted properties.
\end{proof}

We explain how the lemma will be used. A violation of
Lemma~\ref{rational} for the rational realization would give a
support $J$, $|J|\ge2$, and coefficients $x,z$ as in \eqref{two}
with $a\cdot(x-z)=0$ for every $a\in V'|_J$. In particular the
projected mean is an integer affine combination of the projected
labels in $J$. If the projected labels are integral and contained
in a polytope without interior lattice points, the mean lies on a
facet. Positivity puts the entire support on that facet. On any
selected intermediate set $I$ containing $J$, the same argument
can be repeated with a normalized projection defined by $B_I$.
If $J$ lies in a terminal set then $x$ and $z$ agree on $B_J$,
hence on $\Lambda_J$, contradicting \eqref{test} for $V$.
Consequently it suffices to cover all possible supports of violations
by terminal sets. All sets used for this purpose are chosen before
constructing $U'$.

Any family of at most three hyperplanes admits a simultaneous rational
coordinate system. In the dual, independent normal lines may be
sent to coordinate lines. Three distinct dependent lines in a plane
may be sent to the lines of two coordinate vectors and their sum.
In $\K^3$ a given line and at most three planes through it can
likewise be made rational by passing to the quotient by the line
and then lifting a basis.

\begin{lem}[An extra rational row]\label{extra}
On a set $I$ of at least two labels suppose restricted rational
base coordinates have affine rank $j$. If their hull has a relative
interior point in their generated affine lattice, then $h_I\ge j+1$.
\end{lem}
\begin{proof}
If $h_I=j$, every integral row in $\Lambda_I$ is a rational affine
evaluation on the base. Write the point with strictly positive
weights on all labels and also with integral affine coefficients.
The two representations agree on every such row, contrary to
\eqref{test}.
\end{proof}

\section{Stabilization in dimension five}\label{dimfive}

We prove the remaining case of Theorem~\ref{stabilize}.
The argument uses a structural restriction on four-dimensional
configurations. For a configuration with one free row, we project
first onto its rational rows and then back to the original two
facet coordinates. The second map has integral coefficients in
the normalized lattice. This puts a finite restriction on the
arrangement of the multiplicities within the facet.

\subsection{Nine labels and integral levels}

We record the precise consequence of the prismatic description of
nine-point configurations used in \cite{PW3,PW4,WP} and related
rank-three work \cite{HZ}. The proof includes the finite verification
so that the computation uses only the model list in \ref{audit}.

\begin{lem}[Nine labels]\label{nine}
If $|I|=9$ and $k_I\le3$, one can realize the restriction rationally,
preserving $B_I$ as evaluation rows, with labels
\[
 A_1,A_2,A_3,\quad B_{12}^{\pm}, B_{13}^{\pm}, B_{23}^{\pm}
\]
such that $B_{ij}^++B_{ij}^-=A_i+A_j$ for $i<j$ and the three
nonzero differences $B_{ij}^+-B_{ij}^-$ are parallel.
Consequently every integral row in $B_I$ has sum divisible by three.
\end{lem}
\begin{proof}
We have $k_I=3$ since $W(2)=4$. Also $h_I\ge2$ since two levels
carry at most eight labels. The construction in Lemma~\ref{freerow}
retains $B_I$ and gives a rational hollow vertex set by
Lemma~\ref{rational}. Normalize its generated lattice.

Apply the reduction in \ref{audit}. In the unbounded case
a width-one projection is impossible. In the doubled triangle,
the three sides carry at most four labels each and the three
midpoints at most two each. Equality in the resulting bound of
nine forces two labels at each midpoint and one at each corner.
The four labels over a side are coplanar and form a hollow
quadrilateral in their generated affine lattice. This is a trapezoid
by Lemma~\ref{planar}. The segment joining the two middle labels
projects to a point and cannot be parallel to the segment joining
the extremes. The parallel pairing therefore joins extremes to middle
labels. Orient both segments in the same projected direction. Equal
projected increments then imply equal spatial increments, giving the
pair identity. The three middle-pair differences lie in the same
one-dimensional kernel.

In a bounded model enumerate the nine-subsets of its lattice sites.
Reject a collinear triple, a coplanar five, or a coplanar four
having no disjoint parallel pairing. These tests are necessary by
restriction and Lemma~\ref{planar}. In model order the numbers left are
\[
                 10,9,12,0,0,0,1,3,1,0,0,6 .
\]
For each of these 42 sets test the $\binom93$ possible choices of
corners. For each choice assign a pair of the other points to
$12$, a disjoint pair to $13$ and the remainder to $23$. Testing
the three sum identities and parallelism by cross products gives
a successful choice for every set. The exact enumeration is in
\texttt{small.py}. Summing the pair identities proves the last assertion,
since the sum of all nine affine evaluations is three times the sum
of their values at the corners.
\end{proof}

Suppose an integral row takes values in $\{0,\ldots,m\}$ with at
most four labels per level. Order the corner values $x\le y\le z$.
The three pairs have sums $x+y,x+z,y+z$. Since the pair
differences are parallel, either all pairs are constant within
the pair or none is. Enumerate the two entries of each pair in
$\{0,\ldots,m\}$ subject to these rules. For $m=2$ the only load
vectors are
\begin{equation}\label{short}
                   (1,4,4),\quad (3,3,3),\quad (4,4,1).
\end{equation}
For $m=3$ the 18 candidates consist of the following nine and their
reversals, with digits denoting successive loads,
\begin{equation}\label{long}
  0144,\ 0333,\ 0441,\ 1224,\ 1332,\ 1413,\ 2142,\ 2223,\ 3033.
\end{equation}

\begin{lem}\label{eighteen}
On $2\Delta_2$ impose site cap four, side cap nine and
\eqref{short} at every side of mass nine. The total is at most 18,
and equality occupies all six sites.
\end{lem}
\begin{proof}
Let $A$ be the corner total, $D$ the midpoint total. Then
$2A+D\le27$ and $D\le12$, hence $A+D\le19$. At 19 the
possibilities for $(A,D)$ are $(8,11)$ and $(7,12)$. In the first
case all three sides are tight. Their endpoint pairs must be
$(1,4),(4,1)$ or $(3,3)$. Around a triangle this forces three
threes, contrary to $A=8$. In the second case two sides are tight
and all midpoints have load four. The two tight sides force the
corner total to be six or nine, contrary to $A=7$. At 18 a missing
midpoint would give $D\le8$ and $2A+D\ge28$. A missing corner
would leave its opposite side and two other midpoints of total
mass at most $9+8=17$.
\end{proof}
In using the level tests below, the row need only be integral
on the nine labels in question. On each tested line the preimage
of that line has affine rank at most three.

\subsection{The second projection}\label{sec:secondary}

Use barycentric numerators $y_1+y_2+y_3=3$ for $3\Delta_2$.
Order its ten sites by taking $3e_i$ in increasing order, then
$e_i+2e_j$ in lexicographic order of $(i,j)$, $i\ne j$, and finally
$(1,1,1)$. A load vector in this order will be written as a string of
ten digits. For $n\in\{19,20\}$ define a finite set $\mathcal D_n$
of such strings by the following construction.

\begin{enumerate}[label=\textup{(\roman*)}]
\item In each three-dimensional model $M_i$ of \ref{audit}
assign loads $w_u\in\{0,1,2\}$ of total $n$ to its lattice sites.
A line has capacity four and a plane has capacity nine. On every
plane $F$ of mass nine impose
\begin{equation}\label{congruence}
                 \sum_{u\in F} w_u u\in 3\Z^3.
\end{equation}
\item Map the occupied sites to $3\Delta_2$ by two integral affine
functions $x,y$ with independent linear parts, using the coordinates
$(x,y,3-x-y)$. Sum the loads in each fiber. Retain the strings with
site loads at most four and loads at most nine on each line
$y_i=0$ or $y_i=1$ in the three barycentric numerators.
\end{enumerate}

\begin{prop}[Four-dimensional restrictions]\label{rankfour}
Suppose $k_I\le4$ and $|I|\ge19$. Then $e_I\le1$, and $e_I=0$
if $|I|\ge21$. If $e_I=1$ and the labels project by integral
rows of $B_I$ to a two-dimensional configuration in $3\Delta_2$
with site cap four and line cap nine, its ordered load vector belongs
to $\mathcal D_{|I|}$. In particular,
\[
       |\mathcal D_{19}|=2580,\qquad |\mathcal D_{20}|=24 .
\]
Every vector in $\mathcal D_{20}$ has center load four.
\end{prop}
\begin{proof}
We have $k_I=4$ by $W(3)=9$. If $h_I=1$, the normalized projection
has two levels, each of mass at most nine. If $h_I=2$, the site
and line caps are four and nine by Lemma~\ref{projection}. The
width-one case gives at most 18. In the doubled triangle apply
Lemma~\ref{eighteen}, since each side has affine rank at most three
before projection. Thus $h_I\ge3$.

Suppose $h_I=3$, so $e_I=1$. In the unbounded case of \ref{audit}
the quotient has dimension one or two. In dimension one, or at
width one, the labels lie over two planes of the rational projection,
each of mass at most nine. Otherwise the quotient is $2\Delta_2$.
A point and a side line lift to a line and a plane in the
three-dimensional projection. Restoring the one free row gives
affine ranks at most two and three on their preimages, respectively,
hence capacities four and nine. On each side one of the two quotient
coordinates takes the values $0,1,2$ at its three sites. It pulls
back to an integral row, so \eqref{short} applies at mass nine.
Lemma~\ref{eighteen} again gives at most 18.

In a bounded model the site, line and plane caps are $2,4,9$. Every plane of mass nine has $k\le3$ on its labels.
Apply Lemma~\ref{nine} to each of the three integer coordinate
rows to obtain \eqref{congruence}. This is the congruence used
in the rank-four argument of Peng and Wu \cite{PW4}.

Here is the complete count for step (i), allowing any total at
least 19. Each entry counts arrays on a fixed model, without
dividing by symmetries.
\begin{center}
\begin{tabular}{@{}lrrrrrrr@{}}
\toprule
Model &1&2&3&7&12&Other seven&Total\\
\midrule
Mass 19&1,068&6,422&4,152&8&14&0&11,664\\
Mass 20&0&10&13&0&1&0&24\\
Mass $\ge21$&0&0&0&0&0&0&0\\
\bottomrule
\end{tabular}
\end{center}
To reproduce the table, generate line and plane traces by pairs
and noncollinear triples of sites. Only lines with at least three
sites and planes with at least five sites require a check. Assign
the loads recursively. If setting every unassigned site to two
gives total $T$ and trace mass $T_F$, the final total is bounded by
$\min(T,T-T_F+c_F)$ for each trace of capacity $c_F$.
Abandon a branch when this bound is below 19 or any partial load
exceeds its capacity. Check \eqref{congruence} when the last site
of a plane is assigned. These rules exhaust step (i) and prove the
first two assertions.

For the last assertion observe that every integral row in $B_I$
is an integral affine function of the normalized three-dimensional
sites. Its gradient pairs integrally with all site differences.
Those differences generate $\Z^3$ by normalization, so the gradient
and then the constant are integral. The embedding in the model
preserves this property. Thus the original two coordinates are
among the maps in step (ii).

For clarity, the following is the entire map enumeration. The
occupied sites span three dimensions by the plane cap. Choose
four affinely independent sites and assign to them the values of
a scalar affine function in $\{0,1,2,3\}^4$. Recover its coefficients
by determinants. Keep the nonconstant functions with integral
coefficients and all occupied-site values in $[0,3]$. Test every
ordered pair with independent gradients and $x+y\le3$ on the support.
Accumulate the masses and enforce step (ii), removing duplicate
strings. This gives the two displayed cardinalities and the center
condition.

A second computation obtains the same arrays and strings by
enumerating plane normals. A nonconstant scalar row has at most
four levels. Some level carries at least five labels and contains a
noncollinear triple by the line cap. The gradient is a nonzero
integer multiple of the corresponding primitive normal. Its
multiplier has absolute value at most three since the normal has
positive integral width on the occupied sites. This gives another
exhaustive list, with the shifts determined by the range $[0,3]$.
The programs are \texttt{rank3.cpp}, \texttt{project.py} and
\texttt{planes.py} in the electronic material.
\end{proof}

The sets $\mathcal D_n$ impose necessary conditions only. In
particular, absence from $\mathcal D_n$ proves rationality under
the hypotheses of Proposition~\ref{rankfour}, whereas membership
does not determine the deficiency.

\begin{figure}[htbp]
\centering
\begin{tikzpicture}[font=\small]
\begin{scope}[xshift=0cm]
\draw[semithick] (2.07000,3.58535) -- (4.14000,0.00000);
\draw[thin,black!35] (1.38000,2.39023) -- (2.76000,0.00000);
\draw[thin,black!35] (0.69000,1.19512) -- (1.38000,0.00000);
\draw[semithick] (2.07000,3.58535) -- (0.00000,0.00000);
\draw[thin,black!35] (2.76000,2.39023) -- (1.38000,0.00000);
\draw[thin,black!35] (3.45000,1.19512) -- (2.76000,0.00000);
\draw[semithick] (4.14000,0.00000) -- (0.00000,0.00000);
\draw[thin,black!35] (3.45000,1.19512) -- (0.69000,1.19512);
\draw[thin,black!35] (2.76000,2.39023) -- (1.38000,2.39023);
\node[circle,inner sep=0pt,minimum size=5.1mm,fill=white,draw=black!55] at (0.00000,0.00000) {$0$};
\node[circle,inner sep=0pt,minimum size=5.1mm,fill=white,draw=black!55] at (4.14000,0.00000) {$0$};
\node[circle,inner sep=0pt,minimum size=5.1mm,fill=white,draw=black!55] at (2.07000,3.58535) {$0$};
\node[circle,inner sep=0pt,minimum size=5.1mm,fill=white,draw=black!55] at (2.76000,0.00000) {$3$};
\node[circle,inner sep=0pt,minimum size=5.1mm,fill=white,draw=black!55] at (1.38000,2.39023) {$3$};
\node[circle,inner sep=0pt,minimum size=5.1mm,fill=white,draw=black!55] at (1.38000,0.00000) {$2$};
\node[circle,inner sep=0pt,minimum size=5.1mm,fill=white,draw=black!55] at (2.76000,2.39023) {$3$};
\node[circle,inner sep=0pt,minimum size=5.1mm,fill=white,draw=black!55] at (0.69000,1.19512) {$3$};
\node[circle,inner sep=0pt,minimum size=5.1mm,fill=white,draw=black!55] at (3.45000,1.19512) {$3$};
\node[circle,inner sep=0pt,minimum size=5.1mm,fill=black,text=white] at (2.07000,1.19512) {$3$};
\node at (2.07,-.69) {Facet $x_1=0$ at mass 46};
\end{scope}
\begin{scope}[xshift=6.3cm]
\draw[semithick] (2.07000,3.58535) -- (4.14000,0.00000);
\draw[thin,black!35] (1.38000,2.39023) -- (2.76000,0.00000);
\draw[thin,black!35] (0.69000,1.19512) -- (1.38000,0.00000);
\draw[semithick] (2.07000,3.58535) -- (0.00000,0.00000);
\draw[thin,black!35] (2.76000,2.39023) -- (1.38000,0.00000);
\draw[thin,black!35] (3.45000,1.19512) -- (2.76000,0.00000);
\draw[semithick] (4.14000,0.00000) -- (0.00000,0.00000);
\draw[thin,black!35] (3.45000,1.19512) -- (0.69000,1.19512);
\draw[thin,black!35] (2.76000,2.39023) -- (1.38000,2.39023);
\node[circle,inner sep=0pt,minimum size=5.1mm,fill=white,draw=black!55] at (0.00000,0.00000) {$0$};
\node[circle,inner sep=0pt,minimum size=5.1mm,fill=white,draw=black!55] at (4.14000,0.00000) {$0$};
\node[circle,inner sep=0pt,minimum size=5.1mm,fill=white,draw=black!55] at (2.07000,3.58535) {$2$};
\node[circle,inner sep=0pt,minimum size=5.1mm,fill=white,draw=black!55] at (2.76000,0.00000) {$1$};
\node[circle,inner sep=0pt,minimum size=5.1mm,fill=white,draw=black!55] at (1.38000,2.39023) {$4$};
\node[circle,inner sep=0pt,minimum size=5.1mm,fill=white,draw=black!55] at (1.38000,0.00000) {$1$};
\node[circle,inner sep=0pt,minimum size=5.1mm,fill=white,draw=black!55] at (2.76000,2.39023) {$4$};
\node[circle,inner sep=0pt,minimum size=5.1mm,fill=white,draw=black!55] at (0.69000,1.19512) {$2$};
\node[circle,inner sep=0pt,minimum size=5.1mm,fill=white,draw=black!55] at (3.45000,1.19512) {$2$};
\node[circle,inner sep=0pt,minimum size=5.1mm,fill=black,text=white] at (2.07000,1.19512) {$4$};
\node at (2.07,-.69) {A string in $\mathcal D_{20}$};
\end{scope}
\end{tikzpicture}
\caption{Two ordered facet loads of mass 20. The corners in increasing index order are at the lower left, lower right and top. In the array of Wu and Peng the center has load three. Every string admitted by the second projection has center load four at this mass.}
\label{fig:second}
\end{figure}
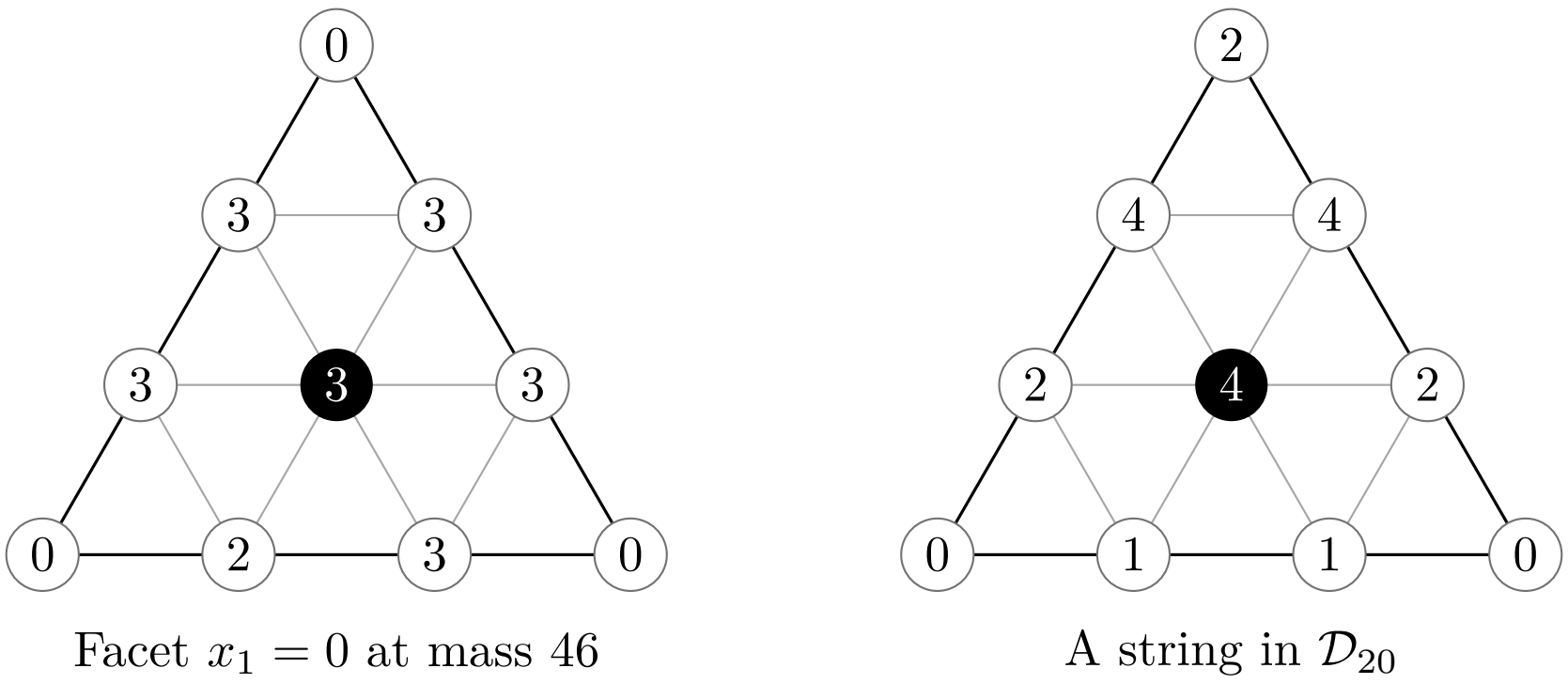

\paragraph{The obstruction at size 46}
Wu and Peng \cite[Section~6]{WP} give a load array on $3\Delta_3$
with total 46, four facets of mass 20 and all their point, line,
plane and prismatic tests satisfied. In the order of the four
barycentric numerators $(x,y,z,3-x-y-z)$ its facet strings are
\[
  \texttt{0003323333},\quad\texttt{0003233333},\quad
  \texttt{0003233333},\quad\texttt{0003333323}.
\]
Each has center load three. Thus all four facets would be rational
by Proposition~\ref{rankfour}. The four-line obstruction disappears
for this array. Figure~\ref{fig:second} compares the first facet
with an element of $\mathcal D_{20}$.

\subsection{Reduction to a polygon or a bounded model}

Suppose now that $N=W(5)>L(5)$ and choose an admissible tuple
attaining $N$ in \eqref{W}. Write $L=L(4)$ and $s_0=\lfloor(N-1)/2\rfloor$.
By \cite{Edel} as recorded in \cite[p.~4]{Z}, and by the segment product,
\begin{equation}\label{nlarge}
          N\ge43,\qquad N>2L,\qquad 20\le L\le s_0 .
\end{equation}
Since $W(4)=L$ we have $k=5$. Lemma~\ref{freerow} gives $l\ge2$,
so $1\le h\le3$. A width-one projection is excluded by
\eqref{nlarge}. If $h=2$, use Lemma~\ref{planar}. If $h=3$, apply the
reduction of \ref{audit}. In its unbounded case take the
one- or two-dimensional quotient, again excluding width one.
Consequently we may use one of the following rational bases in
Lemma~\ref{glue}, with the constant row understood.
\begin{enumerate}[label=\textup{(\alph*)}]
\item Two coordinates on $2\Delta_2$ and three height rows.
The site and line caps are nine and $L$.
\item Three coordinates on a bounded model and two height rows.
The site, line and plane caps are four, nine and $L$.
\end{enumerate}
Indeed, for any base of affine rank $r$ the preimage of a $j$-flat
has affine rank at most $5-r+j$ on the labels. This also applies
when the two base rows come from a quotient of a rank-three
projection. The mean of every prospective violation of \eqref{two}
for the new tuple is an integral point of the base, and the support
lies on a facet containing this point.

\subsection{The doubled triangle}\label{sec:triangle}

Let $a_i$ be the corner masses in nondecreasing order, $m_i$ the
masses at opposite midpoints and $n_i=\sum_j a_j-a_i+m_i$ the side
masses. If every $n_i\ge19$, Proposition~\ref{rankfour} makes
all three sides terminal with $e\le1$. Their coefficient spaces
are full spaces or at most three hyperplanes. Lemma~\ref{glue}
therefore gives a rational admissible realization, contradicting
$N>L(5)$.

The remaining cases are few. Enumerating
$0\le a_1\le a_2\le a_3\le9$ and $0\le m_i\le9$ with
$N=\sum_i(a_i+m_i)\ge43$, $2\max_i n_i<N$ and $\min_i n_i\le18$
gives just the following four rows, all with $N=43$.
\begin{center}
\begin{tabular}{@{}ccc@{}}
\toprule
$a$&$m$&$n$\\
\midrule
$(4,4,8)$&$(9,9,9)$&$(21,21,17)$\\
$(4,5,7)$&$(9,9,9)$&$(21,20,18)$\\
$(4,5,8)$&$(8,9,9)$&$(21,21,18)$\\
$(5,5,7)$&$(9,9,8)$&$(21,21,18)$\\
\bottomrule
\end{tabular}
\end{center}
Let $I$ be the labels above the small side. If $e_I\le1$ the previous
argument applies. Otherwise all three levels $0,1,2$ of the side
are occupied, so $h_I\ge2$ by Lemma~\ref{extra}. Thus $k_I=4$,
$h_I=e_I=2$, and the rational projection on $I$ is a polygon without
interior lattice points. The original level is integral affine on
its normalized lattice.

In the second row, the consecutive levels have masses $(4,9,5)$.
In width one both lines must have mass nine. Where the level
function is nonconstant it is injective on the sites of the line
and takes three values by the site cap four. Two such lines would
contribute at most eight to level one. A constant line must contribute
all nine to level one, leaving the other unable to supply the
endpoints. In the doubled triangle the three corner values are
congruent modulo two. Since the minimum is zero and the maximum
two, value one occurs only at two midpoints. Again its mass is
at most eight. This rules out the second row.

In the other rows both larger sides are rational by
Proposition~\ref{rankfour}. Select $I$ as an intermediate set.
Preserving $B_I$ forces a violation on $I$ to project to an
integral point on the boundary of its rational polygon.
In width one the line masses are $8,9$ or $9,9$. A nine has
deficiency at most one by Lemma~\ref{nine} and its proof.
An eight of deficiency at least two has rational rank one, hence
projects onto two consecutive levels. The restriction of $B_I$
already contains a nonconstant line coordinate, by the site cap
four. It therefore supplies the entire rational space on the eight
labels. A witness is confined to a single level. Each fiber has affine rank at most two and
deficiency at most one. For a doubled triangle the three corners are occupied because the polygon is their hull. At most one midpoint
is missing, since $17>4\cdot4$. Every side with its midpoint has
$k\le3$ and $h\ge2$ on the corresponding subset by Lemma~\ref{extra}.
If a midpoint is missing, a support confined to its edge cannot
have an integral affine mean at that midpoint, since only its two
endpoints are available. Means at the endpoints are covered by
adjacent sides.

There are at most three terminal subsets inside $I$. Their
coefficient spaces of codimension one contain the line $C_I$.
They can therefore be normalized together with $C_I$ in the
quotient by that line. Lemma~\ref{glue} gives the required
contradiction in all cases.

\subsection{Eleven bounded models}

Use the coordinates of \ref{audit}. With point, line and plane
capacities $4,9,L$, respectively, \eqref{weighted} gives the following
bounds. Each is incompatible with \eqref{nlarge}.
\[
\begin{array}{c|cccccccc}
 i&1&4&5&6&7,8&9&10&11\\ \hline
 N\le&L+21&34&36&42&L+20&39&35&\lfloor(2L+86)/3\rfloor
\end{array}
\]
For $M_5$ and $M_{10}$ use the covers in \ref{audit} with the new costs.
For $M_4$, the lines $[000,202]$ and $[100,120]$ cover all sites except
$212,221,240,304$, costing $2\cdot9+4\cdot4=34$. For $M_9$, the two coordinate axes in $z=0$ and the line $x=y=1$ leave only $001,011,101$, giving $3\cdot9+3\cdot4=39$.
In $M_1$ the plane $x=0$ costs $L$, and $x=2$ contains only
$(2,0,0)$. At $x=1$ four sites on $y=0$ and two other sites cost $9+8$.
In $M_6$ the lines $x=1,z=0$ and $x=2,y=0$ cover eight sites, leaving six.
In $M_7$ and $M_8$ the planes $y=0$ and $z=0$, respectively, leave five sites each.

For $M_{11}$ use a triple cover. The prism is given by
$0\le z\le2$, $y\ge0$, $|2x-z|+y\le2$. Write $abc=(a,b,c)$ and set
\[
 u=020,\qquad v=122,\qquad
 A=\{000,002,202\},\qquad B=\{(-1,0,0),100,102\}.
\]
Take the plane $y=0$ twice and the six lines $[u,a]$ for $a\in A$
and $[v,b]$ for $b\in B$. Their midpoints, in the displayed order,
are $010,011,111$ and $011,111,112$. The plane contains $A\cup B$
and $001,101$. Add the points $001,101,011,111$ once each and
$010,112$ twice each. This covers each of the fourteen sites exactly
three times. Consequently
\[
       3N\le 2L+6\cdot9+8\cdot4=2L+86\le N+85,
\]
which gives $N\le42$.

For $M_{12}$, the affine coordinates $(i,j,k)$ of \ref{audit}
give the vertices of a cube and the six face centers. Each parity
class of vertices is a $K_4$ of face diagonals, using every center
once. Fix one class with vertex total $A$ and let $D$ be the
total of all six centers. Then $3A+D\le54$ by the six diagonals
and $D\le24$. If $2A+D\ge43$, then $A\ge10$ and
$3A+D\ge53$. At least five diagonals are tight. On each, the
affine row taking successive values $0,1,2$ is integral on the
labels. Thus the endpoint loads are $(1,4),(4,1)$ or $(3,3)$ by
\eqref{short}. Five edges of a $K_4$ contain a triangle and connect
it to the fourth vertex, forcing all four loads to be three. This
contradicts $A\le54-43=11$. Summing $2A+D\le42$ over the two
classes gives $N\le42$.

There remains $M_2=\{(x,y,z)\ge0:2x+y+z\le4\}$.
At $x=1$ the doubled triangle has mass at most 18 by
Lemma~\ref{eighteen}. Thus $N\le L+18+4\le(N-1)/2+22$.
It follows that $N=43$, $L=21$ and the three levels are tight.
The base $x=0$ is rational by Proposition~\ref{rankfour}, and
all six sites at $x=1$ are occupied.

Each other facet is integrally equivalent to the triangle with
vertices $(0,0),(2,0),(0,4)$, keeping $x$ as first coordinate.
Its center $(1,1)$ is occupied. Whenever there is an occupied site
at $x=0$ on this facet, the center is interior to the occupied hull.
Indeed it lies strictly between the outer sites at $x=1$ and there
are occupied sites on both sides of their line. Lemma~\ref{extra}
gives $h_I\ge3$ on the facet, hence $e_I\le1$.

At least one such facet meets the occupied base, since the three
interior lattice sites of $4\Delta_2$ hold at most 12 labels.
This covers the apex fiber. On a facet missing $x=0$ an integral
mean forces the support to be wholly at $x=1$ or wholly at the apex.
The three collinear sites at $x=1$ give $h_I\ge2$ by
Lemma~\ref{extra} and $k_I\le3$. We thus use at most one terminal
set per nonbase facet. Together with the rational base these sets
satisfy Lemma~\ref{glue}, again a contradiction.

\subsection{The tetrahedron \texorpdfstring{$M_3=3\Delta_3$}{of side length three}}\label{tetra}

Use four nonnegative integer coordinates summing to three.
Let $a_i$, $b_{ij}$ and $d_i$ be the loads at $3e_i$,
$e_i+2e_j$ for $i\ne j$, and $\one-e_i$, respectively. Denote
their respective totals by $A,B,D$, so $N=A+B+D$.
The six edges and the twelve edges of the sections $x_i=1$ give
\begin{equation}\label{tetralines}
                3A+B\le54,\qquad 2B+3D\le108.
\end{equation}
Indeed a site of type $b$ is a corner of one section and a site
of type $d$ is a midpoint in three. Addition gives $N\le54$.
Equality would saturate all eighteen lines. Thus, for distinct
$i,j,k,m$,
\[
 a_i+a_j+b_{ij}+b_{ji}=9,\qquad b_{ij}+b_{ik}+d_m=9.
\]
The three equations in the section with fixed $i$ give
\begin{equation}\label{parityb}
                    2b_{ij}=9-D+d_i+2d_j .
\end{equation}
On substituting into the long-edge equations, we obtain
$(2a_i+3d_i)+(2a_j+3d_j)=2D$ for every pair. All four terms
$2a_i+3d_i$ must therefore equal $D$. In particular
$D\equiv d_i\bmod 2$, making the right side of
\eqref{parityb} odd. This proves $N\le53$.

Write $F_f=\{x_f=0\}\cap 3\Delta_3$, $P_f$ for its occupied sites,
$n_f$ for its mass and $q_f=\one-e_f$ for its unique interior
lattice point. Use the other three coordinates in increasing
index order in the strings of Section~\ref{sec:secondary}.
Mark facets by the following rules.
\begin{enumerate}[label=\textup{(\roman*)}]
\item Mark $F_f$ with \textsf{R} if $n_f>20$, or if $n_f\in\{19,20\}$ and
its string is absent from $\mathcal D_{n_f}$. Such a facet is
rational by Proposition~\ref{rankfour}. The restricted base has
affine rank two by the line cap.
\item Mark $F_f$ with \textsf{U} if $n_f\le18$ and the conjunction
\begin{equation}\label{center}
  q_f\in\operatorname{int}_{F_f}\conv P_f,\qquad
  q_f\in\aff_{\Z}P_f
\end{equation}
fails. Interior here means two-dimensional interior in the facet
plane. The empty set fails the test.
\item An unmarked facet has deficiency at most one.
For $n_f\ge19$ use Proposition~\ref{rankfour}. Otherwise
\eqref{center} and Lemma~\ref{extra} give $h_I\ge3$ on its labels,
and $k_I\le4$.
\end{enumerate}

\begin{lem}[Facet enumeration]\label{enum}
Under the necessary conditions above there is at least one \textsf{R}
and at most two \textsf{U}'s. With two \textsf{U}'s both other facets are \textsf{R} and
the common edge of the two \textsf{U}'s carries no labels.
\end{lem}
\begin{proof}
We give the finite enumeration, its bounds for early termination,
and the totals. One can perform the test \eqref{center} once for
each of the $2^{10}$ possible supports. Translate $q_f$ to zero in
two lattice coordinates. For a full-dimensional set, zero is interior
if and only if every line through zero and a nonzero occupied vector
has occupied vectors strictly on both sides. A separating closed
half-plane can be rotated until it touches such a vector. Compute
$g$ as the gcd of the absolute determinants of pairs of differences
from a fixed occupied point, and $g_0$ as the gcd for pairs of
position vectors. By the lattice index formula $g=g_0>0$ expresses
full dimension and membership of zero in the generated affine
lattice, since the difference lattice is contained in the position
lattice.

For $43\le N\le53$ sort $d_1\le\cdots\le d_4$ by coordinate symmetry.
All loads range from zero to four. Put $b_{ii}=0$ and let $r_i,c_i$
be row and column sums of $(b_{ij})$. For each $i$ independently
generate triples of off-diagonal entries subject to
\[
 r_i+D-d_i\le18,\qquad b_{ij}+d_f+b_{ik}\le9
              \quad (i,j,k,f\text{ distinct}).
\]
The first bound is Lemma~\ref{eighteen} on $x_i=1$. At equality in the
second apply \eqref{short} in the displayed order.
For a choice of four rows set $A=N-D-B$. Require
\[
   0\le A\le16,\qquad 2A\le54-N+D,\qquad A\le4s_0-2N+D .
\]
The latter two inequalities follow from \eqref{tetralines} and
$\sum n_f=3A+2B+D\le4s_0$. Stop a partial choice if its sum or its
greatest possible completion rules out this interval. Finally
enumerate corners of sum $A$ subject to
\[
 n_f=A+B-r_f-c_f+d_f-a_f\le s_0,\qquad
 a_i+b_{ji}+b_{ij}+a_j\le9\quad(i\ne j).
\]
At nine in the last test use \eqref{long} including its reversals.
For each corner use the facet lower bound
$\max(0,A+B-r_f-c_f+d_f-s_0)$ and the upper bounds obtained by
inserting the other lower bounds into the edge inequalities.
No other flat tests are used.

\begin{center}
\begin{tabular}{@{}rrrrr@{}}
\toprule
$N$&Arrays&Minimum number of \textsf{R}'s&One \textsf{U}&Two \textsf{U}'s\\
\midrule
53 &4&4&0&0\\
52 &83&4&0&0\\
51 &839&4&0&0\\
50 &3,800&4&0&0\\
49 &25,493&4&0&0\\
48 &60,623&3&0&0\\
47 &390,594&3&0&0\\
46 &680,560&3&0&0\\
45 &4,747,317&2&0&0\\
44 &6,858,989&1&0&0\\
43 &42,690,182&1&10,424&48\\
\bottomrule
\end{tabular}
\end{center}
These counts retain ties in the sorted $d_i$. All 55,458,484
arrays are included in the zero-, one- or two-\textsf{U} cases. In each
of the 48 two-\textsf{U} arrays there are two \textsf{R}'s and
$a_j+a_k+b_{jk}+b_{kj}=0$, where $j,k$ are the two indices
complementary to the \textsf{U} indices. This is precisely the empty-edge
condition. The code is \texttt{tetra.cpp}. The second implementation
in \texttt{second.py} and \texttt{second.cpp} uses planar convex
hulls and finite quotient lattices for \eqref{center} and checks
the joint counts by a different enumeration.
\end{proof}

The order of the sites affects this argument. Keeping the center
fixed and sorting the three corner loads and the six other boundary
loads separately in both candidate and comparison strings leaves
12,313 arrays at $N=43$ and 57 at $N=44$ with no facet marked \textsf{R}. Omitting just
the mass-19 membership test leaves 53,161 and 132, respectively.
These comparisons concern the strength of the tests and make no
claim about realizability.

\subsection{Localization and completion of the proof}

Retain every facet not marked \textsf{U} as a terminal set. An integral
projected mean on any retained facet forces its entire support
there. A mean common to two \textsf{U}'s is impossible by Lemma~\ref{enum}.
The only remaining possibility is the relative interior of one \textsf{U},
and the mean is then $q_f$.

If $q_f\notin\conv P_f$ or $q_f\notin\aff_{\Z}P_f$, this is
impossible. Otherwise let $G$ be the minimal face of $\conv P_f$
containing $q_f$. It has dimension at most one by the failure of
\eqref{center}. Positivity puts the support on $G$. If
$q_f\notin\aff_{\Z}(P_f\cap G)$, discard this possibility too.
For a singleton $G$ the fiber has $k_I\le2$, so $e_I\le1$
(including the case of one label). For a segment $G$, $k_I\le3$
and $h_I\ge2$ by Lemma~\ref{extra}. Thus at most one terminal
set replaces each \textsf{U}.

By Lemma~\ref{enum} at least one retained facet is rational.
At most three hyperplanes require simultaneous rational coordinates.
Lemma~\ref{glue} now gives a rational admissible $N$-tuple, contrary
to $N>L(5)$.

\begin{proof}[Proof of Theorem~\ref{stabilize}]
Proposition~\ref{main4} treats $t\le4$. The preceding argument
excludes $W(5)>L(5)$, proving equality by \eqref{order}.
The zero-sum asymptotic follows from \eqref{zakasym}.
Since $L(t)\le\liminf_p M_p(t)$ by \eqref{order}, equality of
$L(t)$ and $W(t)$ implies eventual constancy by integrality.
For effectivity, compute $W(t)$ by Proposition~\ref{decision}.
At $N=W(t)+1$ the same procedure lists every exceptional prime
above the asserted value. At $N=W(t)$ enumerate rational solutions
of the finitely many systems in parallel. Equality with $L(t)$
proves that this search terminates. Take a common denominator of
all point coordinates and interpolation coefficients of one such
solution. At every prime not dividing it the reduced equations
still hold, so only prime divisors of that denominator can give
values below $W(t)$. Exact finite-field tests finish the list.
\end{proof}

\section{Empty simplices and zero sums}\label{rank}
\subsection{The correspondence with elementary quotients}\label{corresp}

Put $N=d+1$, let $B$ have columns $(v_i,1)$, and set
$\mathcal L=B^{-1}\Z^N$. Multiplication by $B$ identifies
$\mathcal L/\Z^N$ with $G_\Delta$, since subtracting the first
column from each of the others leaves the edge differences at
height zero. Every member of $\mathcal L$ has integer coordinate
sum. Each nonzero class has a unique representative in $[0,1)^N$.
This representative has coordinate sum one exactly when it gives
a nonvertex lattice point of $\Delta$ in barycentric coordinates.
Indeed, a point of the standard simplex with a coordinate one is
a vertex, and every other point has all coordinates below one.

\begin{prop}[Classification]\label{orbit}
Up to affine lattice equivalence, empty $d$-simplices with quotient
$(\Z/p)^r$ correspond bijectively to affine equivalence classes of
affinely spanning $p$-hollow $N$-point sets in $\Fp^{d-r}$.
The maximum $p$-rank among arbitrary empty simplices is attained by
an elementary quotient.
\end{prop}
\begin{proof}
Identify $(\mathcal L/\Z^N)[p]$ with a subspace $E\le\Fp^N$ by
sending $e$ to $e/p\bmod\Z^N$, using any integer lift. Write $[a]_p$
for the least nonnegative representative of $a$. If $\Delta$ is
empty, then
\begin{equation}\label{code}
 E\subseteq\one^\perp,\qquad
  \sum_i[e_i]_p\ge2p\quad(0\ne e\in E).
\end{equation}
Conversely let $E$ satisfy \eqref{code}. Form
\[
 \mathcal L_E=\{u/p:u\in\Z^N,\ u\bmod p\in E\}.
\]
The coordinate sum is integral and surjective on $\mathcal L_E$.
In its height-one affine lattice the standard simplex is empty
by the preceding representative test. After a choice of affine
lattice basis this is an ordinary lattice $d$-simplex, and its
quotient is $\mathcal L_E/\Z^N\simeq E$. Indeed, subtracting the
height times the first standard basis vector realizes every quotient
class at height zero. There the integral vectors are generated by
the edge differences. Applying this construction to the $p$-torsion
of the original simplex preserves its $p$-rank.

Suppose $\dim E=r$. Take a row basis for $E^\perp$ beginning with
$\one$. Its matrix $A$ has columns $(1,y_i)$ with $y_i\in\Fp^{d-r}$
affinely spanning. Equal columns would give a vector of weight sum
$p$ with entries $1,p-1$ on their two labels. A nonconstant zero sum
of length $p$ on distinct labels has multiplicities in $[0,p-1]$
and gives precisely a forbidden element of $\ker A$. Conversely
every forbidden element gives such a sum. Thus \eqref{code} is
equivalent to distinctness and hollowness, and the construction
reverses by taking $\ker A$.

A basis change fixing the first row acts on the $y_i$ by an
invertible affine map. Relabelling the vertices permutes columns.
For elementary quotients $\mathcal L=\mathcal L_E$, so the labelled
code determines the whole lattice in barycentric coordinates.
An affine lattice isomorphism identifying two simplices permutes
their vertices and extends in these coordinates to precisely that
permutation. Conversely any such permutation identifying the codes
identifies the height-one lattices.
\end{proof}

The correspondence also gives integral coordinates directly. Put
$t=d-r$ and send a chosen affine frame to $0,e_1,\ldots,e_t$.
Let $Y$ collect least-residue lifts of the remaining $r$ columns in
$\Fp^t$. One vertex is the origin and the other $d$ vertices are
the columns of
\begin{equation}\label{block}
                 \begin{pmatrix} I_t&Y\\ 0&pI_r\end{pmatrix}.
\end{equation}
Integer column operations clear $Y$, giving the elementary quotient,
and the homogenized matrix reduced modulo $p$ has precisely the
prescribed affine evaluation space as its row space. Thus the
normalized volume is $p^r$ and the emptiness test is \eqref{code}.
This is the block form used in \cite{AS}.

If $t=m_p(N)$, any $N$-point subset of a $p$-hollow set in $\Fp^t$
spans, since a smaller affine span would contradict minimality.
Here $t\le d$ because $0,e_1,\ldots,e_d$ lie in the binary cube.
Proposition~\ref{orbit} therefore realizes rank $d-t$. Conversely,
a simplex of $p$-rank $r$ gives an $N$-point $p$-hollow set in
$\Fp^{d-r}$, so $t\le d-r$. This proves \eqref{dual}.
In particular, for $0\le r\le d$,
\begin{equation}\label{threshold}
 \mathcal P_{d,r}=\Sp_{d+1,d-r}.
\end{equation}
The same identity shows that, for two primes $p,q$, the inequalities
$\cp(d)\le\operatorname{cr}_q(d)$ for all $d$ are equivalent to
$M_p(t)\le M_q(t)$ for all $t$. Indeed, a violation of the latter inequalities gives a counterexample
to the former by taking $N=M_q(t)+1$ and $d=N-1$ at a violating $t$.

\begin{cor}\label{small}
For every prime $p$, $M_p(1)=2$, $M_p(2)=4$, and $M_p(3)\le10$.
The maximal ranks and least attaining primes satisfy
\[
\begin{array}{c|c|c}
 d &\ce(d)&p(d)\\ \hline
 1\le d\le7 &d-\lceil\log_2(d+1)\rceil&2\\
 8&5&3\\
 10\le d\le15&d-4&2\\
 16\le d\le19&d-4&3\\
 35\le d\le44&d-5&3
\end{array}
\]
In dimension nine the answer is $6$ if $\Sp_{10,3}\ne\varnothing$,
and $5$ otherwise.
\end{cor}
\begin{proof}
The first assertions follow from Theorem~\ref{moment}, the cube,
and $M_2(t)=2^t$. Lemma~\ref{twenty} gives
$M_p(3)\ge9$ and $M_p(4)\ge20$ for every odd $p$. Apply \eqref{dual}
to obtain the rows through dimension $19$ and the alternative
for $d=9$. For $d\le19$ with $d\ne9$, every odd prime attains
$\ce(d)$.

In dimension four Theorem~\ref{moment} gives $M_p(4)\le35$ at
odd primes, while $M_2(4)=16$. Over $\mathbb F_3$ a nonconstant
zero sum of length three is precisely a triple of distinct
collinear points. Thus $M_3(5)=45$ by Edel, Ferret, Landjev and
Storme \cite{EFLS}. For $36\le d+1\le45$ the minimum dimension
over all primes is five, and $M_2(5)=32$ excludes the only smaller
prime than three. This proves the last row. For $20\le d\le34$
the same estimates give $d-5\le\ce(d)\le d-4$.
\end{proof}

\begin{proof}[Proof of Theorem~\ref{mainrank}]
It remains to prove the growth assertions. Theorem~\ref{moment}
implies $M_p(t)\le1+\binom{2t-1}{t}<4^t$ for $t\ge1$. Thus $M(t)$
is an attained finite maximum. Write
\[
 b(N)=\min\{t:M(t)\ge N\}.
\]
Then $d-\ce(d)=b(d+1)$, and the cube and the uniform bound give
\eqref{bounds}.

Products of $p$-hollow sets are $p$-hollow by coordinate projection.
Fix $p,s$ with $s\ge1$. For every $t$,
\[
 M_p(s)^{\lfloor t/s\rfloor}\le M_p(t)\le M(t)\le\gamma^t.
\]
Taking $t$-th roots, then the lower limit, and then the
supremum in $p,s$, gives $M(t)^{1/t}\to\gamma$. This order of
operations avoids multiplying constructions over different fields.
For $1<c<\gamma$, we have $M(t)\ge c^t$ for all large $t$.
As $N\to\infty$ we therefore obtain
\[
 \frac{\log N}{\log\gamma}\le b(N)
 \le\left\lceil\frac{\log N}{\log c}\right\rceil .
\]
Let $c\uparrow\gamma$. Finally $M_3(t)$ is the cap-set extremum, so
the capacity lower bound $2.2202$ of \cite{Fun} applies.
\end{proof}

Keeping the binomial coefficient gives a secondary term in the
unconditional lower bound on the deficit. For $t\ge3$ the binary
value also satisfies $2^t\le\binom{2t-1}{t}$, by induction. Taking
$t=b(N)$ and using Stirling's formula gives
\[
 N\le\frac{4^t}{2\sqrt{\pi t}}\big(1+O(t^{-1})\big),\qquad
 b(N)\ge\log_4 N+\tfrac12\log_4\log_4 N
            +\log_4(2\sqrt\pi)-O(1/\log N)
\]
as $N\to\infty$, since $t\ge\log_4 N$.

\subsection{Prime dependence and the growth constant}\label{sec:growth}

Corollary~\ref{small} and Lemma~\ref{twenty} give a particularly
simple description up to $d=19$. For $d\ne9$ in this range, the
rank is constant on the odd primes and is no smaller there than
at $2$. At $d=9$ the only possible obstruction to monotonicity is
the \emph{finite} set $\Sp_{10,3}$. Its finiteness follows from
Theorem~\ref{stabilize}, and for every prime
\[
             \cp(9)=5+\mathbf 1_{\Sp_{10,3}}(p).
\]
Thus $\ce(9)=5$, monotonicity at $d=9$, and emptiness of $\Sp_{10,3}$
are equivalent. A finite search in the electronic supplement tests small
primes. Theorem~\ref{bound} gives an upper cut-off.
More generally, Theorem~\ref{stabilize} shows that outside a single
finite exceptional set of primes, the equality $\cp(d)=d-4$ holds
exactly for $9\le d\le L(4)-1$. Indeed the first four values of
$M_p(t)$ for $1\le t\le4$ are then $2,4,9,L(4)$. Moreover, outside the same finite
set, enlarged to include exceptions in dimension five,
\[
                 \cp(d)=d-5\quad\Longleftrightarrow\quad
                    L(4)\le d\le L(5)-1.
\]
Indeed, five is the first dimension supporting $d+1$ labels exactly
when $M_p(4)<d+1\le M_p(5)$. Exceptional primes still matter
when maximizing over $p$.

There are two a priori distinct growth rates
\[
 \gamma_p=\lim_{t\to\infty}M_p(t)^{1/t},\qquad
 \gamma_\infty=\lim_{t\to\infty}W(t)^{1/t}.
\]
Both limits exist and equal the corresponding suprema by the product
argument and Corollary~\ref{joint}. We have
\[
 \gamma=\sup_p\gamma_p,\qquad
 \gamma_\infty\le\liminf_{p\to\infty}\gamma_p
 \quad\text{if } M_p(t)\text{ stabilizes for every fixed }t.
\]
Without any stabilization hypothesis,
$\gamma_\infty\le\limsup_{p\to\infty}\gamma_p\le\gamma$, by first
fixing $t$ and using $M_p(t)^{1/t}\le\gamma_p$. The formulas
\[
 \max_{1\le t\le T}M(t)^{1/t}\nearrow\gamma,\qquad
 \max_{1\le t\le T}W(t)^{1/t}\nearrow\gamma_\infty
\]
are effective lower approximations by real algebraic numbers.
They give no rate of convergence. The stronger bound
$\gamma_3>2.22920646813$ reported in \cite{Lu} would transfer
directly to $\gamma$. The numerical estimate in Theorem~\ref{mainrank} uses \cite{Fun}.
Whether $\gamma=\gamma_3$ remains open here.

For a fixed odd prime the stronger exponential estimate is
Naslund's theorem \cite[Theorem~2, arXiv version]{Nas},
\[
 \gamma_p\le
 \inf_{0<x<1}\frac{1+x+\cdots+x^{p-1}}{x^{(p-1)/p}}
 \le 4(1-2^{-p})2^{-1/p}<4.
\]
The second inequality takes $x=1/2$. Only the assertion for sets
with no nonconstant zero sum of length $p$ is used. It is
unconditional. Also $\gamma_2=2$.
Consequently if $\gamma=4$ then
$p(d)\to\infty$. Indeed a fixed prime occurring infinitely often
as $p(d)$ has $\gamma_p=\gamma$, by applying the inverse growth
argument of Theorem~\ref{mainrank} at that prime along the given
subsequence. The displayed strict upper bound would preclude this.

\subsection{Zero-sum constants}\label{sec:EGZ}

Write $s(G)$ for the least length forcing a zero-sum subsequence
of length $\exp(G)$ in every sequence in the finite abelian group
$G$. By \cite[Theorem~1.2]{Z},
\[
          s(\Fp^t)/p=M_p(t)+o(1)\qquad(p\to\infty)
\]
for fixed $t\ge1$. Thus the set of accumulation points of these
ratios is an effectively computable finite set of integers. More
precisely, if $\delta_{t,j}$ is the density of primes with $M_p(t)=j$,
then for every bounded continuous $\varphi:\R\to\R$,
\[
 \lim_{X\to\infty}\frac1{\pi(X)}
   \sum_{p\le X}\varphi\!\left(\frac{s(\Fp^t)}p\right)
           =\sum_{j=1}^{M(t)}\delta_{t,j}\varphi(j).
\]
Indeed the error in replacing the arguments by $M_p(t)$ tends to
zero in the average, by continuity at the finitely many possible
integers. Corollary~\ref{joint} evaluates the resulting limit.
In particular
\[
       s(\Fp^4)=L(4)p+o(p),\qquad s(\Fp^5)=L(5)p+o(p).
\]
For general integer moduli one must distinguish the two limits.
In fact for every $t\ge1$,
\begin{equation}\label{power2}
 \liminf_{n\to\infty}\frac{s((\Z/n\Z)^t)}{n}=2^t,\qquad
 \limsup_{n\to\infty}\frac{s((\Z/n\Z)^t)}{n}\ge W(t).
\end{equation}
The second assertion follows along primes. For the first take
$n-1$ copies of every binary vector. Any zero sum of length $n$
would be constant coordinatewise. Conversely the resulting lower
bound $2^t(n-1)+1$ is exact along powers of two, by the classical
pairing argument of Harborth. For $n=2$ this is pigeonhole.
For the step from $n$ to $2n$, pair terms in each parity class
of a sequence of length $2^t(2n-1)+1$. At most $2^t-1$ terms are
unpaired, by parity, leaving at least $2^t(n-1)+1$ pairs.
Divide each pair sum by two in $(\Z/n\Z)^t$ and apply the induction
hypothesis. This proves \eqref{power2}. For $t\ge3$ the ordinary
limit cannot exist, since $W(t)\ge9\cdot2^{t-3}>2^t$.

\subsection{A consequence for cones of mixed heights}\label{sec:mixed}
The same rank estimate applies to local cones in a fan even when the
ray heights differ. Fix $n\ge3$ and an integer $B\ge1$. In a lattice $L$
of rank $n$ take a primitive integral functional $H$ and independent
primitive generators $v_1,\ldots,v_n$ of a full-dimensional
simplicial cone $C$. Require
\[
 \{u\in L\cap C : u\text{ primitive},\ 1\le H(u)\le B\}
       =\{v_1,\ldots,v_n\}.
\]
Let $R_B(n)$ be the largest possible minimum number of generators of
$G=L/\sum_i\Z v_i$ under these conditions.

\begin{cor}\label{weightedrank}
For every $B\ge1$ one has
\[
  \ce(n-2)\le R_B(n)\le\ce(n),\qquad
  n-R_B(n)\sim\frac{\log n}{\log\gamma}
       \quad(n\to\infty)
\]
with the asymptotic equivalence uniform in $B$.
\end{cor}
\begin{proof}
Fix a prime $p$ and realize $G[p]$ in ray coordinates as a code
$E\le\Fp^n$ of dimension $r$, as in Proposition~\ref{orbit}.
Every nonzero word $e$ satisfies $\sum_i[e_i]_p>p$. Otherwise
$\sum_i([e_i]_p/p)v_i$ would be a nonzero lattice point of height
at most $B$. It cannot be on an existing ray by primitivity, so its
own primitive generator would contradict the hypothesis.

Let $a_1,\ldots,a_n$ be the columns of a full row rank matrix with
kernel $E$. They are nonzero and distinct since a zero column or a
repetition gives a word with residue sum at most $p$. The set
$\{0,a_1,\ldots,a_n\}$ is $p$-hollow. In a nonconstant zero sum of
length $p$ the multiplicities of the nonzero columns would give a
nonzero word with residue sum at most $p$. Thus $n+1\le M_p(n-r)$
and $r\le\cp(n)$ by \eqref{dual}. Maximizing in $p$ proves the
upper bound.

For the reverse inequality use the homogenized cone of an empty
$(n-2)$-simplex realizing $\ce(n-2)$. Multiply its height functional
by $B$ and append an independent integer axis of height one. The
new height is primitive and the quotient is unchanged. A point off
the extra axis has height at least $B$, with equality only on one
of the old generators by emptiness. The asserted asymptotic now
follows by applying Theorem~\ref{mainrank} to the two endpoints.
\end{proof}

\begin{prop}\label{strongcone}
For $n\ge3$ one has
\[
 R_1(n)=\ce(n-1),\qquad
 R_B(n)\ge\ce(n-1)\quad\text{if }B>p(n-1).
\]
\end{prop}
\begin{proof}
At $B=1$ the height-one slice is an empty $(n-1)$-simplex and its
quotient is the ray quotient by homogenization. Conversely every
empty simplex gives such a cone. Every point of height one is
primitive.

Let $p=p(n-1)$ and $B>p$. We may assume $\ce(n-1)>0$.
Choose an extremizing elementary quotient in Proposition~\ref{orbit}
with code $E\ne0$ and lattice $\mathcal L_E\subseteq\Q^n$.
Use the positive orthant and choose $i$ with $e_i\ne0$ for some
$e\in E$. Define
\[
                  H(x)=B\sum_j x_j-px_i .
\]
This functional is integral on $\mathcal L_E$. The coordinate
generators are primitive by integrality of ordinary coordinate
sum. Their heights are $B$ and $B-p$, both positive. Any common
prime divisor of all values of $H$ divides both $B$ and $p$.
If $p\mid B$, evaluation on the indicated residue lift $[e]_p/p$
gives $H([e]_p/p)\equiv-e_i\pmod p$, excluding this divisor.

Every nonzero fractional class has least nonnegative representative
$y$ with $\sum_j y_j\ge2$ by \eqref{code}. Hence
$H(y)\ge2B-(p-1)>B$. Every orthant point in this class is $y$
plus a nonnegative integral vector. An integral point involving
a coordinate outside $i$ and any further summand has height above
$B$. This leaves precisely the coordinate generators as primitive
points of height at most $B$, proving the claim.
\end{proof}

This estimate controls the number of generators. Even a cyclic
quotient can have unbounded order. For instance, in the positive
orthant with lattice $\Z^4+\Z(1,-1,1,-1)/p$ and ordinary coordinate
sum, the representative in $[0,1)^4$ of every nonzero class has height two. The only rays
of height one are the four axes, yet their index is $p$.

\section{Exceptional primes and cyclicity rank in dimension nine}\label{cutoff}

By \eqref{threshold}, an empty nine-simplex of cyclicity rank six
exists precisely when $\Sp_{10,3}$ is nonempty. Theorem~\ref{stabilize}
makes this spectrum finite since $L(3)=9$. We give an explicit
bound on its primes without enumerating the systems of
Proposition~\ref{decision}. We build integral rows one at a time
and bound the primes at which their rank can drop by controlling
their largest minors.

\begin{lem}[Elementary transference]\label{transfer}
If $D$ is a full lattice in an $n$-dimensional Euclidean space, with
Euclidean covering radius $\mu(D)$ and dual $D^*$, then
\[
 \mu(D)\lambda_1(D^*)\le T_n,\qquad
 T_n^2=\frac34\big((4/3)^n-1\big).
\]
Here $\lambda_1$ is the shortest nonzero length.
\end{lem}
\begin{proof}
Choose a basis of $D^*$ by taking a shortest vector and repeating
on the orthogonal projection along each vector already chosen. At
each stage the chosen vector is primitive, so the projected group
is a lattice and a basis lifts. Let $s_i$ be the resulting
Gram--Schmidt lengths. In the $i$th projected lattice lift the next
shortest vector and reduce its component along the current one to
length at most $s_i/2$. Minimality gives
$s_i^2\le s_{i+1}^2+s_i^2/4$, so
$s_i^2\ge(3/4)^{i-1}s_1^2$. The dual basis in reverse order
has Gram--Schmidt lengths $s_n^{-1},\dots,s_1^{-1}$, by duality of
the two flags of orthogonal complements. Rounding in that basis,
starting from the last orthogonal direction, leaves error at most
half the corresponding length in each direction. Thus
$4\mu(D)^2\le\sum_i s_i^{-2}$, as required.
\end{proof}

We give all constants in the next lemma to make the cutoff
reproducible. For $b\in P$ say that $q$ has \emph{weight at least
$\alpha$ on $b$} if $q\in\alpha b+(1-\alpha)P$. Smaller weights
are then also possible. Weights multiply on substitution.

\begin{lem}[An interior lattice point with prescribed weight]\label{depth}
Let $P$ be a full-dimensional lattice polytope in dimension
$0\le h\le3$ with an interior lattice point. For every $b\in P$
some lattice point of $P$ has weight at least $1/C_h$ on $b$, where
\[
                   (C_0,C_1,C_2,C_3)=(1,2,6,342).
\]
For $b$ interior the resulting point is interior.
\end{lem}
\begin{proof}
We use two observations. First, if an integral level of a primitive
lattice form cuts the interior of a polytope of width $w$ in that
direction, and both extreme levels are at distance at least $\eta$
from this level, one can move $b$ to that section retaining weight
at least $\eta/w$ on $b$. Mix $b$ with a point of the opposite
extreme level.

Second, consider an interval with endpoint denominators at most
$D$ containing an interior integer. Some integer has weight at
least $1/(D+1)$ on any specified point. If the length is at least
$(D+1)/D$, the contraction with this weight has length at least
one. Otherwise the interior integer has distance at least $1/D$
from either endpoint and survives the contraction.

Dimension zero is immediate. The interval argument with $D=1$
gives dimension one. In dimension two use Hurkens's bound
$1+2/\sqrt3$ on the lattice width of a body with lattice-free
interior \cite[Theorem~4.1, arXiv version 2]{AWW}. If
$\frac16 b+\frac56 P$ misses the lattice, scaling gives
$w(P)\le(6/5)(1+2/\sqrt3)<3$. The width is an integer at least
two. The middle section at width two has endpoints of denominator
at most two in lattice coordinates on its line, by interpolation
on the edges. It contains an interior integer. The two observations
therefore give weight at least $(1/2)(1/3)=1/6$.

In dimension three use the flatness estimate
$\operatorname{Flt}(3)<3.972$ of Averkov, Codenotti, Macchia and
Santos \cite{ACMS}. If the contraction with weight $1/342$ on
$b$ contains no lattice point, then
\[
                 w(P)<3.972\cdot342/341<4 .
\]
In a minimum-width direction take a section through an interior
lattice point. The two gaps are at least one, so a point $b'$ of
this section retains weight at least $1/3$ on $b$. The section
is a rational polygon $Q$ with vertex denominators at most three,
since a crossing edge has integral heights differing by at most
three. All section coordinates are taken in affine lattice bases.

Contract $Q$ with weight $1/100$ on $b'$. Success gives weight
$1/300$. Otherwise the planar bound gives width
$v\le(100/99)(1+2/\sqrt3)<11/5$. Again take a minimum-width
direction and a section through an interior lattice point. The two
positive gaps to the extremes are rational with denominators at
most three and sum $v$. If the smaller gap is $1/3$, the other is
below $28/15$, hence at most $5/3$. Otherwise the smaller gap is
at least $1/2$. In either case its ratio to $v$ is at least $1/6$.

Each endpoint of the resulting interval has denominator at most 18.
Indeed, for a crossing edge with vertices of denominators
$d_1,d_2\le3$ and heights $r_1,r_2$, linear interpolation at an
integer height gives a denominator dividing the positive integer
$d_1d_2|r_1-r_2|$. This integer is below $6\cdot11/5$ unless
both denominators are three. In that case it is a multiple of three
below $9\cdot11/5$, hence at most 18. Vertices already on the
section satisfy the same bound. The interval observation now
gives weight at least $1/(3\cdot6\cdot19)=1/342$.
\end{proof}

\begin{thm}[Exceptional-prime bound]\label{bound}
If $M_p(3)\ge10$, then $p\le8\,451\,880\,991$.
\end{thm}
\begin{proof}
Take ten $p$-hollow labels. Their affine evaluation space $V$ has
dimension four by $M_p(2)=4$. Form the dual lattices
\[
 \Lambda=\{a\in\Z^{10}:a\bmod p\in V\},\qquad
 \mathcal L=\Lambda^*=\Z^{10}+\tfrac1p V^\perp ,
\]
using integer lifts in the last expression. Indeed, since
$p\Z^{10}\subseteq\Lambda$, every dual vector is $w/p$ with
$w\in\Z^{10}$, and the dual condition is exactly $w\bmod p\in V^\perp$.
A strictly positive such vector of sum one would give positive
multiplicities $w_i$ of total $p$ whose weighted sum of the labels
vanishes modulo $p$. This contradicts hollowness.

Start with $A=\one$, and suppose that $A$ has $h+1$ integral rows,
including $\one$ first, independent modulo $p$ and in $\Lambda$.
Write its columns as $(1,b_i)$ and let $\Delta$ be the maximum
absolute full-row minor. Let $P$ be the hull of the $b_i$ in their
generated affine lattice. A $j$-flat of the projection carries at
most $M_p(3-h+j)$ labels. Indeed the restricted integer matrix has
rank at most $j+1$ over $\Q$, hence also modulo $p$, and at most
$3-h$ more rows complete the row basis of $V$.

For $h\le3$, $P$ must contain an interior lattice point in
the affine lattice generated by its columns. For $h=0$
this is automatic. At $h=1$ the contrary would give two levels
with at most four labels each. At $h=2$ the width-one case gives
the same bound and the doubled triangle gives at most nine by the
edge count in Proposition~\ref{projbound}, using line and point
capacities $4,2$ in the projection. At $h=3$ each point, line and plane carries at
most $1,2,4$ labels, respectively. \ref{audit} gives at
most nine. The incidence argument there needs only these capacities
and absence of interior lattice points.

Apply Lemma~\ref{depth} to $b=10^{-1}\sum b_i$ after normalization.
Returning to the original coordinates we find $z\in\Z^{10}$ and
$x\in\R^{10}$ with
\[
              Ax=Az,\quad\sum_i x_i=1,\quad x_i\ge(10 C_h)^{-1}.
\]
Indeed the chosen lattice point is an integer affine combination
of the columns, and the weight on the mean supplies the coordinate
lower bound. Set $U=\ker_{\R}A$ and $D=\mathcal L\cap U$. 
For any $d\in D$, the error $u=x-z-d$ belongs to
$U\subseteq\one^\perp$. Orthogonally projecting a coordinate vector
onto $\one^\perp$ gives $|u_i|\le\sqrt{9/10}\,\|u\|_2$.
Thus
\[
           \mu(D)\ge\operatorname{dist}(x-z,D)
                    \ge\frac{\sqrt{10/9}}{10C_h}.
\]
Otherwise some $z+d\in\mathcal L$ is strictly positive in every
coordinate and has sum one.

The dual of $D$ in $U$ is the orthogonal projection of $\Lambda$.
For the nontrivial inclusion, $D$ spans $U$ by rationality and is
primitive in $\mathcal L$. An integral functional on $D$ extends
to one on $\mathcal L$ by completing a lattice basis. Hence
Lemma~\ref{transfer} gives $a\in\Lambda$ with
\[
             0<\|\operatorname{proj}_U a\|\le10 C_h T_{9-h}\sqrt{9/10}.
\]
Append $a$. The rank over $\Q$ increases. A new full minor is the
pairing of $a$ with a signed cofactor vector supported on $h+2$
positions, lying in $U$, with entries at most $\Delta$ in absolute
value and sum zero. Its Euclidean norm is at most
$\Delta\sqrt{2\lfloor(h+2)/2\rfloor}$. To see this, the squared
norm is at most $\Delta$ times the sum of absolute values, and
the smaller of the two sign classes bounds their common mass.

Thus, starting with $B_0=1$, the new maximum minor is bounded by
\[
 B_{h+1}=\left\lfloor 10C_h T_{9-h}
                 \sqrt{(9/10)\,2\lfloor(h+2)/2\rfloor}\,B_h\right\rfloor.
\]
The four successive bounds are
$40,\ 2\,786,\ 699\,822,\ 8\,451\,880\,991$,
as can be checked by squaring using rational arithmetic.
Whenever rank drops modulo $p$ relative to the rational rank,
$p$ divides a nonzero minor of the new full size and is bounded by
its absolute value. Otherwise continue. The fifth row must cause
such a drop because $\dim V=4$.
\end{proof}

Combining the theorem with $M_2(3)=8$ and the checks in
the electronic supplement leaves only primes in the interval
$59\le p\le8\,451\,880\,991$ as possible members of
$\Sp_{10,3}$. The bound makes the search finite but leaves the
emptiness of this spectrum undecided.

\subsection{Further questions}

The first open case of the descent argument is $t=6$. Even when
there are just two free rows, the rational base may have dimension
four. It would be useful to replace the classification of the
base by a bound on how many of its faces can carry incompatible
rational restrictions. A separate problem is to compute $L(4)$
and $L(5)$ explicitly. On the arithmetic side, can some
$\Sp_{N,t}$ have density strictly between zero and one? Such a
spectrum would preclude eventual constancy in that dimension.

\appendix
\renewcommand{\thethm}{\Alph{section}.\arabic{thm}}
\section{Incidence bounds in dimension three}\label{audit}

We isolate the geometric bound used both in descent and in
Theorem~\ref{bound}. The classification of maximal integral
lattice-free polyhedra is the external input. We include all
coordinates and give the counting certificates in full.

\begin{lem}\label{incidence}
Let a finite multiset of lattice points have full-dimensional hull
in $\R^3$ with no interior lattice point. If each point, line and
plane carries at most $1,2,4$ labels, respectively, then there are
at most nine labels.
\end{lem}

For a rational admissible configuration of affine dimension three,
normalize the affine lattice of its labels to $\Z^3$. Its hull has
no interior lattice point by Lemma~\ref{rational}. The same lemma
applies to every restriction. The capacities follow from
$L(1)=2$ and $L(2)=4$, independent of the three-dimensional claim.
This proves $L(3)\le9$ once the lemma is proved. Zakharov
\cite[discussion after Conjecture~1.6]{Z} points to the appendix of
his fourth arXiv version for the earlier proof.

\begin{proof}[Proof of Lemma~\ref{incidence}]

Let $N$ denote the number of labels. We separate two cases.

\paragraph{Reduction to the bounded list}
Successively adjoin a lattice point outside the current polytope
whenever the enlarged hull still has no interior lattice point.
If this stops, the polytope is $\Z^3$-maximal, since any larger
integral polyhedron is the convex hull of its lattice points and
would supply a further point to adjoin. The equivalence of
maximalities in \cite{AKW} and the classification
\cite[Theorem~2.2, arXiv version 2]{AWW} place it, up to lattice equivalence, among
$M_1,\ldots,M_{12}$ in the notation of \cite{AWW}.

If the process continues indefinitely, the closure $C$ of the
increasing union is unbounded, since a bounded set has only finitely
many lattice points. Its interior remains free of lattice points.
Indeed a small simplex enclosing any proposed interior lattice point
could be approximated by a simplex from some finite stage still
enclosing that point. There is a nonzero recession direction $v$
of $C$, obtained by taking a convergent subsequence of normalized
directions to points tending to infinity and using convexity.
Let $E$ be the smallest rational linear subspace containing $v$.
The ray $\R_+ v$ is dense modulo $\Z^3$ in the subtorus given by $E$.
For example, the averages of each character along the ray tend to
zero unless its index annihilates $v$, in which case it annihilates
$E$. Approximation by trigonometric polynomials gives Haar measure
on that subtorus in the limit.

Let $\pi:\R^3\to\R^3/E$ be the quotient map. The group $\pi(\Z^3)$
is a full lattice because $E$ is rational. Project the original
polytope into this quotient space.
If an interior point of its image were a lattice point, there would
be an interior lift $x$ with $x+E$ meeting $\Z^3$, since a surjective
linear map carries the interior onto the interior of the image.
Then $x+\R_+v$ approaches lattice points arbitrarily closely, whereas
a fixed open ball about $x$ translates along that ray inside $C$.
This contradicts lattice-freeness. In particular the quotient
cannot have dimension zero, for then its unique point would be
an interior lattice point. Since $E\ne0$, the dimension of the quotient is one
or two. In dimension one, or in the planar width-one case,
the labels lie on two planes, giving $N\le8$. The only other
possibility by Lemma~\ref{planar} is $2\Delta_2$. The preimages of
its three edge lines are planes and those of its three midpoints
are lines. Every label lies on exactly two of these six flats,
so $2N\le3\cdot4+3\cdot2=18$.

\paragraph{The twelve containers}
We specify our numbering by the following vertex lists, using
\cite[Theorem~2.2, arXiv version 2]{AWW}. Write $O=(0,0,0)$ and
take convex hulls throughout. For $1\le i\le7$ the four vertices
are $O,(a,0,0),(u,b,0),(v,0,c)$, with
\[
\begin{array}{c|rrrrrrr}
 i&1&2&3&4&5&6&7\\ \hline
 a&2&2&3&1&1&3&4\\
 b&3&4&3&4&5&3&2\\
 c&6&4&3&4&5&3&4\\
 u&0&0&0&2&2&1&1\\
 v&0&0&0&3&3&2&2
\end{array}
\]
For $i=8,9$ use $(-a,0,0),(0,-a,0),(2,0,0),(0,2,0),(1,1,b)$
with $(a,b)=(2,2),(1,3)$, respectively. For $i=10,11$ the
vertices are $T\cup(T+u)$ with
\[
\begin{array}{c|c|c}
 i&T&u\\ \hline
 10&\{(1,0,0),(0,1,0),(-1,-1,0)\}&(1,2,3)\\
 11&\{(1,0,0),(-1,0,0),(0,2,0)\}&(1,0,2)
\end{array}
\]
For $M_{12}$ take $(-i+j+k,i+j+k,2k)$ with $i,j,k\in\{0,1\}$.

\paragraph{Certificates for the bounded list}
The following table supplies a direct multiple cover of each
$M_i\cap\Z^3$. In the table $X_a,Y_a,Z_a$ denote $x=a,y=a,z=a$,
respectively. Three digits $abc$ denote the point $(a,b,c)$.
The notation $[u,v]$ denotes the entire line through $u,v$.
An equation denotes its plane. A multiplier in front of parentheses
means repetition. Assign a point cost one, a line cost two and a plane
cost four. If each lattice point is covered at least $m$ times with
total cost $c$, incidence counting gives $mN\le c$.

\begin{center}
\small
\setlength{\tabcolsep}{4pt}
\begin{tabular}{@{}rrlrr@{}}
\toprule
$i$ & $|M_i\cap\Z^3|$ & Flats with multiplicities & $m$ & $c$\\
\midrule
1 &23& $X_0,X_1,(2,0,0)$ &1&9\\
2 &22& $X_0,X_1,(2,0,0)$ &1&9\\
3 &20& $2(X_0,Y_0,Z_0,x+y+z=3)$ &5&48\\
 && $X_1,Y_1,Z_1,x+y+z=2$ &&\\
4 &10& $2x-y-2z=0,\ 2x-z=2$ &1&8\\
5 &12& $[000,111],[100,110],[101,203],[212,231]$ &1&8\\
6 &14& $Y_0,Z_0,X_1,X_2,111,211$ &2&18\\
7 &18& $Y_0,Y_1,120$ &1&9\\
8 &18& $Z_0,Z_1,112$ &1&9\\
9 &14& $X_0,Y_0,Z_0,2([111,112]),011,101$ &2&18\\
10&14& $[001,112],[011,012],[111,122],000,123$ &1&8\\
11&14& $Y_0,z-x=0,z-x=1,[002,011],[100,111],010,112$ &2&18\\
12&14& $2(X_0,X_1),x+y-2z=0,2y-z=2,x-y-z=-2$ &3&28\\
\bottomrule
\end{tabular}
\end{center}

For instance $M_3=3\Delta_3$ has nonnegative integer barycentric
numerators $(x,y,z,3-x-y-z)$ summing to three. Every zero counts
twice and every one once. The three partitions of three give
multiplicity at least five. All rows can be checked directly from
the displayed vertices. An exact verification
enumerates the integer bounding box, retaining points on the inner
side of each supporting plane through three noncollinear vertices,
then evaluates the displayed incidences. In every row $c<10m$.
For the first two
rows $x=2$ occurs only at $(2,0,0)$. Rows four and five cost
$2\cdot4=8$ and $4\cdot2=8$, respectively. Since $N$ is integral
this proves the lemma.
\end{proof}

The fractional optimality of the displayed covers can also be certified. Under capacities $(1,2,4)$ the exact fractional maxima, in the order $M_1,\ldots,M_{12}$, are
\[
 9,9,48/5,8,8,9,9,9,9,8,9,28/3.
\]
They equal the ratios $c/m$ in the table. The corresponding integer maxima are their floors. Matching feasible loads and rational dual weights are included in the incidence certificates. Thus the selected covers are optimal among fractional affine-flat covers for these capacities, even though their reweightings need not be optimal in dimension five.

\section*{Computational material and data availability}
The accompanying files include the code, data, tables, timing logs,
a SHA-256 inventory and instructions for running \texttt{reproduce.py}.
The dimension-five proof uses exact integer and rational arithmetic.
On an AMD EPYC 9V45 with Python 3.12.16 and GCC 14.2.0 (C++17,
\texttt{-O3}), \texttt{dimension5/run\_checks.py} took 22.39 seconds
including compilation, of which 8.53 seconds were spent running the
tetrahedron executable. Supplement~S3 describes the second
implementations, which share the model list and geometric conventions.

The Lean 4.36.0 project checks selected algebraic implications, finite
witnesses, covering certificates and arithmetic bounds, including the
triple cover of $M_{11}$. Five of the 48 theorem reports depend on
native evaluation. The geometric descent, the prime-spectrum theorem
and the large enumerations in Section~\ref{dimfive} are outside its scope.

\end{document}